\documentclass[11pt]{amsart}
\usepackage{comment}
\usepackage{amsmath,amssymb,mathrsfs, xcolor, geometry}
\usepackage{hyperref}
\hypersetup{linkbordercolor = {white}, citebordercolor = {white},}

\usepackage[alphabetic]{amsrefs}

\usepackage[alphabetic]{amsrefs}

\usepackage{float}

\numberwithin{equation}{section}

\theoremstyle{definition}
\newtheorem{thm}[equation]{Theorem} 
\theoremstyle{definition}
\newtheorem{definition}[equation]{Definition}
\newtheorem{prop}[equation]{Proposition} 
\newtheorem{cor}[equation]{Corollary}

\newtheorem{lemma}[equation]{Lemma}
\newtheorem{remark}[equation]{Remark}

\newcommand{\ovl}[1]{\overline{#1}}

\newcommand{\pair}[1]{\langle #1\rangle}
\newcommand{\set}[1]{\left\{#1\right\}}
\newcommand{\ppair}[1]{\left\langle #1\right\rangle}
\newcommand{\pr}[1]{\left(#1\right)}
\newcommand{\abs}[1]{\left|#1\right|}
\newcommand{\bb}[1]{\mathbb{#1}} \newcommand{\td}[1]{\widetilde{#1}}

\newcommand{\tr}{\text{tr}}
\newcommand{\D}{\Delta}

\newcommand{\n}{\nabla}

\newcommand{\h}{\textbf H}
\newcommand{\Ric}{\text{Ric}}
\newcommand{\bd}{\partial}
\newcommand{\N}{\mathbf{n}}

\newcommand{\QA}{Q_{\rm area}}
\newcommand{\V}{\text{Vol}}

\title{Stability of Lagrangian shrinking surfaces}

\author{Tang-Kai Lee}
\author{Yng-Ing Lee}

\address{Department of Mathematics, Columbia University, New York, NY 10027, USA}
\email{leetk@math.columbia.edu}

\address{Department of Mathematics, National Taiwan University, Taipei 10617, Taiwan}
\email{yilee@math.ntu.edu.tw}

\date{\today}

\begin{document}
\begin{abstract}
    We prove two classification results in $\mathbb R^4.$
    First, we classify Hamiltonian stationary Lagrangian shrinkers that are Hamiltonian stable.
    This class includes the shrinkers constructed by the second-named author and Wang that are asymptotic to the Schoen--Wolfson cones.
    In particular, we show that among them, only the embedded M\"obius shrinker is Hamiltonian stable. 
    The second classification result is for oriented $F$-stable Lagrangian shrinkers.
    The $F$-instability of the M\"obius shrinkers except the embedded one is also obtained. 
    Together with the work by the first-named author with Braxton and Zhu, it follows that both the area stability and the $F$-stability distinguish the embedded M\"obius shrinker from the other asymptotic conical shrinkers in the family.
\end{abstract}
\maketitle

\section{\bf Introduction}
\label{sec:intro}

A Lagrangian submanifold is an $n$-dimensional submanifold in a $2n$-dimensional symplectic manifold on which the symplectic form vanishes. 
On a K\"ahler manifold, its K\"ahler form defines a symplectic structure that is related to the Riemannian structure by its complex structure $J$. 
One can then define the notion of a minimal Lagrangian submanifold that is Lagrangian and a critical point of the area functional. 
Minimal Lagrangian submanifolds possess many nice properties. 
It has a special beautiful expression of the second variational formula of the area functional~\cite{C81, O90}. 
Moreover, in Calabi-Yau manifolds, it is area minimizing and is equivalent to a special Lagrangian submanifold up to some phase \cite{HL82}. 
Special Lagrangians play an important role in Mirror Symmetry and Sting Theory. 
The existence of minimal Lagrangian submanifolds thus becomes a desirable fundamental problem to investigate.

One natural approach is applying geometric measure theory and minimizing the area in the Lagrangian category. 
In their seminal paper \cite{SW01}, Schoen and Wolfson proved the existence and regularity of Lagrangian minimizers in a fixed Lagrangian homological class of a K\"ahler surface. 
However, because the Lagrangian minimizers are only critical points of a constrained variational problem for the area functional, they are not necessarily minimal. 
Schoen--Wolfson proved that in dimension 2, every Lagrangian minimizer is smooth except some isolated singularities that include branched points and cone points. 
When the ambient space is a K\"{a}hler-Einstein surface and a closed Lagrangian minimizer does not have any cone singularities, the minimizer can be proved to be minimal. 
The cone singularities thus can be considered as obstructions to the existence problems of closed special Lagrangians or minimal Lagrangians in the variational approach. 
Cone singularities do occur in  Lagrangian minimizers on some K3
surfaces~\cite{W05}.

Blow-ups near these cone singularities give non-flat Lagrangian cones that are
Hamiltonian stationary. 
Note that these cone singularities cannot be resolved by any smooth oriented Lagrangian surfaces. 
Schoen--Wolfson classified all Hamiltonian stationary Lagrangian cones in $\mathbb R^4,$ that are determined by a pair of coprime positive integers $(p, q)$ with $p>q$. 
They also proved that these cones are Hamiltonian stable when $p-q=1$ and Hamiltonian unstable when $p-q>1$. 
We refer to Section~\ref{sec:prelim} for the definitions of Hamiltonian stationarity and Hamiltonian stability. 
We note that recently it has been shown in \cite{GLO26} that a Schoen--Wolfson cone minimizes the area
among Lagrangian disks spanning its boundary with degree one if and only if $p-q=1.$

Another canonical approach to the construction of minimal Lagrangians and  special Lagrangians is the mean curvature flow, as the negative gradient
flow of the area functional. 
However, singularities of the flow are generally unavoidable and block the continuation of the flow. 
Understanding these singularities is therefore a central problem in the study of the mean curvature flow. 
In a geometric flow, the singularity often models on a soliton solution. 
In the case of mean curvature flows , one type of soliton solutions of particular interest are those moving by scaling in the Euclidean space that include shrinkers and expanders.  
In \cite{LW09}, the second-named author and M.-T.~Wang constructed Hamiltonian stationary Lagrangian shrinkers and expanders asymptotic to these Schoen--Wolfson cones, and glued them together to yield eternal solutions of the Brakke motion, a weak formulation
of the mean curvature flow.

The first main theorem of this paper classifies Hamiltonian stationary Lagrangian shrinkers that are Hamiltonian stable.
In the statement, we further assume finite entropy, which is equivalent to the properness condition \cite{CZ13}.
All the submanifolds considered in this paper are assumed to be smoothly immersed, connected, complete, and without boundary.
We do not a priori assume embeddedness. 

\begin{thm}
    \label{thm:H-stable-classification}
    Let $\Sigma$ be a Hamiltonian stationary Lagrangian shrinker with finite entropy in $\bb R^4.$
    If $\Sigma$ is Hamiltonian stable, then $\Sigma$ is isometric to one of the following.
    \begin{enumerate}
        \item The plane $\bb R^2,$
        \item the round cylinder $\bb R\times\bb S^1(\sqrt 2),$
        \item the Clifford torus $\Psi^{11},$ which is $\bb S^1(\sqrt 2)\times \bb S^1(\sqrt 2),$ or
        \item the M\"obius shrinker $F^{21},$ which is an embedded M\"obius bundle.
    \end{enumerate}
\end{thm}

The classification is based on direct computations and a classification result in \cite{CL10}, which essentially implies that a properly immersed Hamiltonian stationary Lagrangian shrinker in $\bb R^4$ is either the plane, the round cylinder, or one of the shrinkers constructed in \cite{LW09,LW10}.
The explicit parametrizations of these shrinkers are recorded in \eqref{eq:F-cyl-parametrization} and \eqref{eq:psi-cyl-parametrization}.
The Hamiltonian stability of the round cylinder and the Clifford torus are classical results \cite{O93,M95}.
We show that the M\"obius shrinker is then the only Hamiltonian shrinker among the rest of the possibilities.
The stability proof follows the same spirit of \cite{BLZ} by decomposing a test function to its Fourier modes.

The second part of this paper deals with $F$-stability of a shrinker.
It was first introduced by Colding--Minicozzi~\cite{CM12} for hypersurface flows and was generalized to all codimensions in~\cite{AS13, ALW, LL15}.
Classifying stable shrinkers may allow us to possibly avoid most of the singularity models, which do not seem possible to classify, by perturbing the flows.
The classification of $F$-stable shrinkers in codimension one was obtained in \cite{CM12}, and the only  $F$-stable codimension one shrinkers are the plane and the round sphere.
In joint work with Braxton and Zhu \cite{BLZ}, the first-named author proved that the M\"obius shrinker $F^{21}$ is $F$-stable.
Here, we further classify oriented $F$-stable Lagrangian shrinkers in $\bb R^4.$

\begin{thm}
    \label{thm:F-stable-classification}
    Let $\Sigma$ be an oriented Lagrangian shrinker with finite entropy in $\bb R^4.$
    If $\Sigma$ is $F$-stable, then $\Sigma$ is the plane.
\end{thm}

This classification is based on a weighted second variation formula developed by Su~\cite{S21}.
In the surface case, we use Su's formula to derive a stability inequality for a non-compact shrinker in Proposition~\ref{prop:stab-ineq}, which resembles the usual stability inequality for minimal hypersurfaces.
Besides oriented shrinkers in \cite{LW09,LW10}, Theorem~\ref{thm:F-stable-classification} also applies to oriented shrinkers constructed in \cite{JLT}.
We note that the non-existence of a compact oriented Lagrangian $F$-stable shrinker in $\bb R^4$ follows by combining previous work \cite{S00, LZ17}, which was also observed in \cite{CM21}.

Theorem~\ref{thm:F-stable-classification} leaves the nonorientable case open.
Since many shrinkers in \cite{LW09, LW10} are homeomorphic to a M\"obius strip or a Klein bottle, we verify their $F$-instability separately.
This is done by finding explicit unstable directions orthogonal to translations and dilation.

\begin{thm}
\label{thm:main-4}
     Let $(p,q)$ be a pair of positive coprime integers with $p\ge q$.
    Then among the shrinkers $F^{pq}$'s and $\Psi^{pq}$'s, only the M\"obius shrinker $F^{21}$ is $F$-stable.
\end{thm}


Both Theorems~\ref{thm:F-stable-classification} and~\ref{thm:main-4} contribute to the program of classifying linearly stable singularities for Lagrangian mean curvature flow; see also \cite{AS13, LL15, Y16, LZ17, ELS, CM21, Sz26, BLZ}.
The $F$-instability of these shrinkers aligns with the expectation that there should not be too many stable singularity models.
In fact, as a consequence of the classification result of Colding--Minicozzi, all asymptotically conical codimension one shrinkers are $F$-unstable, and this class includes most of the shrinkers that have been constructed in $\bb R^3.$
The stability of the M\"obius shrinker $F^{21}$ is thus surprising, which could be compared with the Ricci flow counterpart in \cite{NO25} that shows the linear stability of the FIK shrinker \cite{FIK03}.
On the other hand, despite their instability, tangent flows modeled on these asymptotically conical shrinkers are unique~\cite{LZ-tangent} and all of them are expected to arise as tangent flows of a closed mean curvature flow based on the result established in codimension one \cite{LZ-closed}.
This again suggests the significance of Theorems~\ref{thm:F-stable-classification} and~\ref{thm:main-4} as they tell us that the appearance of these shrinkers as tangent flows may be avoided by local perturbation.

The Hamiltonian stability of the asymptotically conical shrinkers constructed in \cite{LW09} is discussed in Section~\ref{sec:LW-AC}, and the stability of the compact shrinkers constructed in \cite{LW10} is discussed in Section~\ref{sec:LW-cpt}. 
We combine these results and prove Theorem~\ref{thm:H-stable-classification} in Section~\ref{sec:classify-H-stable}.
For the $F$-stability, we prove Theorem~\ref{thm:F-stable-classification} in Section~\ref{sec:F-stable-classificaiotn} and Theorem~\ref{thm:main-4} in Section~\ref{sec:index-form}.

\subsection*{Acknowledgment}
T.-K. Lee found discussion with Mu-Tao Wang related to Su's formula helpful.
T.-K. Lee acknowledges the support from the AMS-Simons Travel Grant. 
Y.-I. Lee is partially supported by NSTC grant 112-2115-M-002-004-MY3 and National Center for Theoretical Sciences, Mathematics Division.

\subsection*{Note on AI}
After the authors had obtained the results, ChatGPT was used to check some of the computations and to locate existing references. 
Y.-I. Lee also used ChatGPT to assist with exploring some possible test functions in Section~\ref{sec:Ham-instab} at the initial stage. 
No math ideas or arguments were generated by AI.
This article does not contain LLM-generated text.

\section{\bf Preliminaries}
\label{sec:prelim}

\subsection{Hamiltonian stationarity and Hamiltonian stability}
\label{sec:H-minimal}

Oh introduced the notion of Hamiltonian stationary for Lagrangian submanifolds and its Hamiltonian stability in \cite{O93}. 
The notion of Hamiltonian stability for minimal Lagrangians appeared earlier in \cite{O90}.

\begin{definition}
   A Lagrangian submanifold  $\Sigma$ immersed in a K\"{a}hler manifold $M$  is called a {\bf Hamiltonian stationary} Lagrangian if it is a critical point of the area functional for Hamiltonian variations with compact support. 
   Here a {\bf Hamiltonian variation} means that the variation normal vector field is of the form $J\n f$ for some smooth function $f$ on $\Sigma.$
   \end{definition}
   
 \begin{definition}  
 A Hamiltonian stationary Lagrangian $\Sigma$ is called {\bf Hamiltonian stable} if the second variation of the area with respect to any Hamiltonian variation with compact support is non-negative.
   \end{definition}

The first and second variation formulas of area for Hamiltonian deformation were derived in~\cite{O93}*{Theorems 2.4 and 3.4}; 
see also \cite{SW01}*{Section~6} for the derivation. 
For a normal vector field $V$ on a Lagrangian submanifold $\Sigma$ of a K\"ahler manifold $(M,\omega),$ denote the one form $\iota_{V}\omega$ restricted on $\Sigma$ by $\alpha _V$. 
When $V=J\n f$, we have $\alpha _V=-df.$ 
The following properties summarize the formulas needed in our setting.

 \begin{prop}[\cite{O93}]
\label{prop:H-1st-var-for-area} 
        Assume $\Sigma$ is a Lagrangian submanifold in a K\"{a}hler manifold. Given a Hamiltonian variation $V=J\n f$ where $f$ is a smooth function with compact support, the first variation of the area is
        \begin{align*}
        \frac{dA_t}{dt}|_{t=0}=\int_{\Sigma} f\cdot d^*\alpha _H\,dx, 
        \end{align*}
        where $\h$ is the mean curvature vector and $d^*$ is the Hodge-dual of the exterior derivative $d$ on $\Sigma$ with respect to the induced metric.
        In particular, $\Sigma$ is Hamiltonian stationary if and only if $d^*\alpha _H=0$.       
\end{prop}

\begin{prop}[\cite{O93}]
\label{prop:H-2nd-var-for-area} 
    Let $\Sigma$ be a Hamiltonian stationary Lagrangian in $\bb C^n.$
    Given a Hamiltonian variation $V=J\n f$ where $f$ is a smooth function with compact support, the second variation of the area is
    \begin{align*}
    \QA(f)
    :=\int_\Sigma 
    \pr{|\D f|^2 + \pair{J\n f,\h}^2 - 2\pair{\h, A(\n f,\n f)}}\,dx,
    \end{align*}
    where $\h$ and $A$ are the mean curvature vector and the second fundamental form of $\Sigma.$
\end{prop}

\subsection{Classification of Hamiltonian stationary shrinkers}

In \cite{CL10}*{Theorem~1}, Castro--Lerma classified local models of Hamiltonian stationary Lagrangian shrinkers.
A {\bf shrinker} is a smooth submanifold that satisfies $\h=-x^\perp/2;$ see Definition~\ref{def:shrinker}.
As a direct consequence of their result and the analyticity of shrinkers, a global classification for such shrinkers with finite entropy follows and we record it in the following theorem.
Note that by \cite{CZ13}, a shrinker has finite entropy if and only if it is properly immersed.

\begin{thm}
\label{thm:CL-classification}
    Let $F\colon \Sigma^2\to\bb C^2$ be a Hamiltonian stationary Lagrangian shrinker with finite entropy.
    Then $F$ is isometric to one of the following.
    \begin{enumerate}
        \item 
        The plane $\bb R^2$ and finite-covers of the round cylinder $\bb R\times\bb S^1(\sqrt 2).$ 
        \item 
        One of the non-compact shrinkers $\td F^{pq}$ given in \eqref{eq:F-cyl-parametrization} and finite-covers of their quotients $F^{pq}.$
        \item 
        One of the compact shrinkers $\td\Psi^{pq}$ given in \eqref{eq:psi-cyl-parametrization} and finite-covers of their quotients $\Psi^{pq}.$
    \end{enumerate}
\end{thm}

There are uncountably many shrinkers considered in the two families in \cite{CL10}*{Propositions 2 and 3}.
We use the properness or the finite entropy assumption to restrict to the case when the coefficients are rational numbers and hence lead to the parametrizations in \eqref{eq:F-cyl-parametrization} and \eqref{eq:psi-cyl-parametrization}; see also~\cite{CL10}*{Remarks~2 and~5}.

\subsection{Shrinkers and $F$-stability}
\label{sec:F-stability}
Next, we recall the Colding--Minicozzi theory on stability properties of shrinkers \cite{CM12}, whose high codimensional version was studied in \cite{AS13,ALW,LL15}.
Given an $n$-dimensional submanifold $\Sigma$ in $\bb R^N,$ its $F$-functional or Gaussian area is defined to be 
\begin{align*}
F(\Sigma):= \frac 1{(4\pi)^{n/2}} \int_\Sigma e^{-|x|^2/4} dx,
\end{align*}
and more generally, for any $x_0\in\bb R^N$ and $t_0>0,$ 
\begin{align*}
F_{x_0,t_0}(\Sigma)
:= \frac 1{(4\pi t_0)^{n/2}} \int_\Sigma e^{-|x-x_0|^2/(4t_0)} dx.
\end{align*}

\begin{definition} 
\label{def:shrinker}
A submanifold $\Sigma$ is called a {\bf shrinker} of mean curvature flow  if $\h=-x^\perp/2$, which is equivalent to being a critical point of the functional $F=F_{0,1}.$

\end{definition}

\begin{definition}
    Let $\Sigma$ be an $n$-dimensional shrinker in $\bb R^N.$
    We say $\Sigma$ is {\bf $F$-stable} if for any compact variation $\Sigma_s$ of $\Sigma,$ there exist variations $x_s$ of $0$ and $t_s$ of $1$ such that $\bd_s^2 F_{x_s,t_s}(\Sigma_s)|_{s=0} \ge 0.$
\end{definition}

In practice, we will use the equivalent condition given in \cite{LL15}.
If $\Sigma$ is a complete shrinker, the second variation of the $F$-functional is related to the index form 
\begin{align*}
Q_F(V):= \frac 1{\pr{4\pi}^{n/2} }
\int_\Sigma \left(|\nabla^\perp V|^2
- g^{ik}g^{j\ell} \pair{A_{ij}, V}\langle A_{k\ell},V\rangle
-\frac{1}{2}|V|^2 \right) e^{-|x|^2/4}\,dx. 
\end{align*}
Then to test the $F$-stability of $\Sigma,$ it suffices to evaluate $Q$ for those vector fields orthogonal to translations and dilation.

\begin{prop}
[\cite{LL15}]
\label{prop:LL15}
    Let $\Sigma$ be a shrinker with finite entropy and consider 
    \begin{align*}
    S_\Sigma
    := \set{V\in C^\infty(N\Sigma): |V|\text{ and }|\n^\perp V| \text{ are of polynomial growth}}.
    \end{align*}
    Then $\Sigma$ is $F$-stable if and only if $Q_F(V)\ge 0$ for any $V\in S_\Sigma$ such that 
    \begin{align*}
    \int_\Sigma \pair{V,\h}\,e^{-|x|^2/4}dx
    = \abs{\int_\Sigma V\,e^{-|x|^2/4}dx}
    = 0.
    \end{align*}
\end{prop}

Note that integration by parts make sense when we take weighted integrals of the norms of vector fields in $S_\Sigma$ by the standard cut-off argument and the dominated convergence theorem.

\section{\bf Hamiltonian stability of the family of asymptotically conical shrinkers
}
\label{sec:LW-AC}

\subsection{The Lee--Wang family of asymptotically conical shrinkers}
\label{sec:M-geometry}

In \cite{LW09}, the second-named author and M.-T. Wang constructed a family of Lagrangian shrinkers that are asymptotic to the Schoen--Wolfson $(p,q)$-cones $C_{p,q}$ for any coprime $p$ and $q.$
For any positive coprime integers $p>q,$ consider $\td F^{pq}\colon \bb S^1\times \bb R\to\bb R^4\simeq \bb C^2$ defined by\footnote{The shrinkers constructed in \cite{LW09}*{Section 2.2} have an additional $i$ factor in the second complex component and have different scales.}
\begin{align}\label{eq:F-cyl-parametrization}
\td F^{pq}(\theta,r)=\pr{\sqrt{\frac{2(p-q)}p} e^{ip\theta}\cosh(r), \sqrt{\frac{2(p-q)}q} e^{-iq\theta}\sinh(r)}.
\end{align}
When $p$ is odd, we define $F^{pq}:=\td F^{pq}$ as an immersion of $\bb S^1\times \bb R.$
When $p$ is even and hence $q$ is odd (because $p$ and $q$ are coprime), the symmetry $\td F^{pq}(\theta+\pi,-r)=\td F^{pq}(\theta,r)$ implies that the immersion descends to
\begin{align*}
F^{pq}\colon (\bb S^1\times\bb R)/\sim\,\to\bb R^4
\end{align*}
where the equivalence relation is defined by $(\theta+\pi,-r)\sim(\theta,r)$ and hence $ (\bb S^1\times\bb R)/\sim$ is a M\"obius bundle.
Note that $F^{pq}$ is not embedded unless $(p,q)=(2,1).$

Fix $p$ and $q$ as above.
There are locally defined tangent vectors 
\begin{align*}
F^{pq}_\theta&= \pr{i\sqrt{2p(p-q)} e^{ip\theta}\cosh(r), - i \sqrt{2q(p-q)}e^{-iq\theta}\sinh(r)}\,\, \text{ and}\\
F^{pq}_r&= \pr{\sqrt{\frac{2(p-q)}p} e^{ip\theta}\sinh(r), \sqrt{\frac{2(p-q)}q} e^{-iq\theta}\cosh(r)}.
\end{align*}
The Lagrangian condition allows us to obtain two locally defined normal vectors
\begin{align*}
\N_1&= JF^{pq}_\theta 
= \pr{
    -\sqrt{2p(p-q)} e^{ip\theta} \cosh(r), 
    \sqrt{2q(p-q)} e^{-iq\theta}\sinh(r)
}
\,\,\text{ and}\\
\N_2&=JF^{pq}_r 
= \pr{
    i\sqrt{\frac{2(p-q)}p}  e^{ip\theta}\sinh(r), 
    i\sqrt{\frac{2(p-q)}q}  e^{-iq\theta}\cosh(r)
}.
\end{align*}
Straightforward calculations lead to 
\begin{align*}
g := {F^{pq}}^* g_{\rm euc}
= 2(p-q)\omega(r)\,d\theta^2
+ \frac{2(p-q)}{pq}\omega(r)\, dr^2
\end{align*}
where $\omega(r) = p\cosh^2r + q\sinh^2r,$
and 
\begin{align*}
A_{\theta\theta}
&= \frac 1{\omega(r)} \pr{p^2\cosh^2r - q^2\sinh^2r}\N_1=\frac 1{\omega(r)} \pr{(p-q)\omega(r)+pq}\N_1,\\
A_{rr}&
= \frac {-1}{\omega(r)} \, \N_1,\,\,\text{ and }\,\,
A_{\theta r}
= \frac {-pq}{\omega(r)}\, \N_2
\end{align*}
where $A(Y,Z)=\n^\perp_Y Z$ is the second fundamental form of the immersion $F^{pq}.$
Combining these implies that the mean curvature vector of $F^{pq}$ is 
\begin{align*}
\h = \tr_g A
= -\frac 12 {F^{pq}}^\perp
& = \frac 1{2 \omega} \N_1.
\end{align*}

\subsection{Stability of $F^{21}$}

In this section, we prove the following stability result.

\begin{thm}
\label{thm:H-stability}
    The Hamiltonian stationary Lagrangian M\"obius shrinker $F^{21}$ is Hamiltonian stable.
\end{thm}

We denote the image of $F^{21}$ by~$\Sigma$ in this section.
Given a smooth function $f$ with compact support on $\Sigma,$ we decompose $f$ into its Fourier modes
\begin{align*}
f=\sum_{m\ge 0} \pr{u_m(r)\,\cos m\theta + v_m(r)\, \sin m\theta},
\end{align*}
where $u_m$ and $v_m$ are even when $m$ is even and $u_m$ and $v_m$ are odd when $m$ is odd.
Then
\begin{align*}
\pair{J\n f,\h}
&= \ppair{\frac 1{2\omega}f_\theta \N_1
+ \frac{1}{\omega}f_r \N_2, \frac 1{2\omega}\N_1}
= \frac{f_\theta}{4\omega^2}\cdot |\N_1|^2
= \frac{1}{2\omega} f_\theta
,\\
\D f
&= \frac 1{2\omega}\pr{f_{\theta\theta}+2\,f_{rr}}, \text{ and}\\
\pair{\h, A(\n f,\n f)}
&= \ppair{\frac 1{2\omega}\N_1, \pr{\frac 1{2\omega}f_\theta}^2 \cdot \frac 1\omega \pr{4\cosh^2r-\sinh^2r}\N_1
+ \pr{\frac 1\omega f_r}^2\cdot \pr{\frac{-1}\omega \N_1}
}\\
&= \frac{\omega+2}{4\omega^3}f_\theta^2
- \frac{1}{\omega^3}f_r^2,
\end{align*}
where we recall that $\omega(r)=2\cosh^2 r+\sinh^2 r$.
Thus, since the volume form is $\sqrt 2\omega\,d\theta\,dr,$
\begin{equation}\label{eq:Q-f-21}
\begin{split}
\QA(f)
&= \int_\Sigma
\pr{|\D f|^2 + \pair{J\n f,\h}^2 - 2\pair{\h, A(\n f,\n f)}}\,dx\\
&= \int_0^\infty \int_0^{2\pi}
\pr{
\frac 1{4\omega^2} \pr{f_{\theta\theta}+2\,f_{rr}}^2
+ \frac 1{4\omega^2} f_\theta^2
- 2\pr{\frac{\omega+2}{4\omega^3}f_\theta^2
- \frac{1}{\omega^3}f_r^2}
}\sqrt 2\omega\,d\theta\,dr.
\end{split}
\end{equation}
Using the orthonormality of $\frac 1{\sqrt\pi}\cos m\theta$ and $\frac 1{\sqrt\pi}\sin m\theta$ $(m\ge 1)$ 
with respect to $\int_0^{2\pi}\pair{\cdot,\cdot}\,d\theta,$ we get
\begin{align*}
\QA(f)
= \sum_{m\ge 1}\sqrt 2\pi \int_0^\infty\Bigg(
&\frac 1{4\omega} m^4\pr{u_m^2 + v_m^2}
- \frac 1\omega m^2\pr{u_mu_m'' + v_mv_m''}
+ \frac 1\omega \pr{(u_m'')^2 + (v_m'')^2}\\
& - \frac{\omega+4}{4\omega^2} m^2\pr{u_m^2 + v_m^2}
+ \frac 2{\omega^2} \pr{(u_m')^2 + (v_m')^2}
\Bigg) dr\\
&\hspace{-2.8cm}
+ 2\sqrt 2 \pi \int_0^\infty\pr{
\frac 1\omega (u_0'')^2
+ \frac 2{\omega^2} (u_0')^2 
}dr.
\end{align*}
Thus, we consider the form
\begin{align}\label{eq:Qm-original}
Q_m(u)
:= \int_0^\infty 
\pr{\frac{m^2}{4\omega} \pr{m^2-1-\frac 4\omega}u^2
- \frac{m^2}\omega uu''
+ \frac{1}\omega (u'')^2
+ \frac 2{\omega^2} (u')^2
}dr
\end{align}
for any $m\ge 0,$ and hence 
$$\QA(f) = \sqrt 2\pi \sum\limits_{m\ge 1} \pr{Q_m(u_m)+Q_m(v_m)} + 2\sqrt 2 \pi Q_0(u_0).$$
Integrating the $uu''$ term by parts and using that either $u$ or $u'$ is odd, we get
\begin{align*}
-\int_0^\infty \frac{1}\omega uu'' dr
= \int_0^\infty \pr{
\frac{1}\omega (u')^2
- \frac{\omega'}{\omega^2} uu'
}dr
&= \int_0^\infty \pr{
\frac{1}\omega (u')^2
+ \frac{\omega''\cdot \omega^2 - \omega' \cdot 2\omega\omega'}{2\omega^4} u^2
}dr\\
&= \int_0^\infty \pr{
\frac{1}\omega (u')^2
+ \pr{-\frac 2\omega + \frac 3{\omega^2} + \frac 8{\omega^3}} u^2
}dr,
\end{align*}
so
\begin{align}\label{eq:Qm-another}
Q_m(u)
=&\, \int_0^\infty \pr{
\frac 1\omega (u'')^2
+ \pr{\frac 2{\omega^2} + \frac{m^2}\omega}(u')^2
+ \frac{m^2}{4\omega}\pr{m^2-9+\frac 8\omega + \frac{32}{\omega^2}}u^2
}dr.
\end{align}
It follows that $Q_m(u)\ge 0$ for $m=0$ and $m\ge 3,$  and $Q_m(u)=0$ if and only if $u\equiv 0.$
For the cases when $m=1$ and $m=2,$ we deal with them in the following two propositions.

\begin{prop}
\label{prop:H-stable m=1}
    If $u$ is an odd function with compact support, then 
    \begin{align*}
    Q_1(u)
    = \int_0^\infty \pr{
    \frac{\sinh^2r}{\omega(r)} \pr{\pr{\frac{u(r)}{\sinh(r)}}''}^2
    + \frac{9\sinh^4r + 18\sinh^2r + 4}{\omega^2(r)}  \pr{\pr{\frac{u(r)}{\sinh(r)}}'}^2
    }dr.
    \end{align*}
    In particular, $Q_1(u)\ge 0$ and $Q_1(u)=0$ if and only if $u\equiv 0.$
\end{prop}

\begin{proof}
    When $m=1,$ by \eqref{eq:Qm-another},
    \begin{align*}
    Q_1(u)
    = \int_0^\infty \pr{
    \frac 1\omega (u'')^2
    + \pr{\frac 2{\omega^2} + \frac{1}\omega}(u')^2
    + \frac{1}{4\omega}\pr{-8+\frac 8\omega + \frac{32}{\omega^2}}u^2
    }dr.
    \end{align*}
    We write $u(r)=s(r)\cdot v(r)$, where $s(r):=\sinh(r).$
    If we further write $c(r):=\cosh(r),$ it follows that
    \begin{align*}
    u&=sv,\\
    u'&= sv'+cv,\text{ and}\\
    u''&= sv'' + 2cv' + sv.
    \end{align*}
    Therefore,
    \begin{align*}
    Q_1(u)
    =&\int_0^\infty
    \pr{
        \frac 1\omega\pr{sv''+2cv'+sv}^2
        + \pr{\frac 2{\omega^2}+\frac 1\omega}\pr{sv'+cv}^2
        + \pr{-\frac 2\omega+\frac 2{\omega^2}+\frac 8{\omega^3}}s^2v^2
    }dr\\
    =& \int_0^\infty 
    \pr{
        \frac{s^2}{\omega}\pr{v''}^2
        + \pr{\frac{4c^2+s^2}\omega + \frac{2s^2}{\omega^2}}\pr{v'}^2
        + \pr{\frac{c^2-s^2}\omega + \frac{2c^2+2s^2}{\omega^2} + \frac{8s^2}{\omega^3}}v^2
    }dr\\
    &+\int_0^\infty \pr{
        \frac{4sc}\omega v''v'
        + \frac{2s^2}\omega v''v
        + \pr{\frac{6sc}{\omega} + \frac{4sc}{\omega^2}}v'v
    }dr.
    \end{align*}
   Integration by parts and using $c^2-s^2=1$ give
    \begin{align*}
    \int_0^\infty \frac{4sc}\omega v''v'\,dr
    = \int_0^\infty \frac{-4c^4 - 6c^2s^2-2s^4+12s^2c^2}{\omega^2} \pr{v'}^2\, dr= \int_0^\infty \frac{-2s^2-4}{\omega^2} \pr{v'}^2\, dr
    \end{align*}
    and
    \begin{align*}
    \int_0^\infty \frac{2s^2}\omega v''v\,dr
    = \int_0^\infty -\frac{2s^2}\omega \pr{v'}^2\, dr
    + \int_0^\infty \frac{-8sc}{\omega^2}v'v\,dr.
    \end{align*}
    Combining the final term with the original $v'v$-term and integrating them by parts gives
    \begin{align*}
    &\int_0^\infty \pr{\frac{6sc}{\omega} + \frac{4sc}{\omega^2} + \frac{-8sc}{\omega^2}}v'v\,dr
    = -\int_0^\infty 
    \pr{
    \frac{-s^2+4}{\omega^2}
    + \frac{24s^4+24s^2}{\omega^3}
    }
    v^2\,dr.
    \end{align*}
    Combining all of these, we get that in the integral, the coefficient of $\pr{v''}^2$ is $s^2/\omega,$ 
    the coefficient of $\pr{v'}^2$ is
    \begin{align*}
    \pr{\frac{4c^2+s^2}\omega + \frac{2s^2}{\omega^2}}
    +  \frac{-2s^2-4}{\omega^2}
    + \frac{-2s^2}\omega
    = \frac{9s^4+18s^2+4}{\omega^2},
    \end{align*}
    and the coefficient of $v^2$ is
    \begin{align*}
    -\pr{
    \frac{-s^2+4}{\omega^2}
    + \frac{24s^4+24s^2}{\omega^3}
    }
    + \pr{\frac{c^2-s^2}\omega + \frac{2c^2+2s^2}{\omega^2} + \frac{8s^2}{\omega^3}}
    =0.
    \end{align*}
    The simplifications of the coefficients of $\pr{v'}^2$ and $v^2$ are straightforward and use the relation $\omega=2c^2+s^2=2+3s^2.$
    Thus, the formula for $Q_1$ follows.

    Finally, note that if $Q_1(u)=0,$ then $u(r)=c\cdot\sinh r$ for some $c\in\bb R.$
    Since $u$ has compact support, this implies $c=0$ and the rigidity follows.
\end{proof}

\begin{prop}
\label{prop:H-stable m=2}
    If $u$ is an even function with compact support, then 
    \begin{align*}
    Q_2(u)
    = \int_0^\infty \Bigg(
    & \frac{\cosh^2r}{\omega(r)} \pr{\pr{\frac{u(r)}{\cosh(r)}}''}^2
    + \frac{18\sinh^2r\cosh^2r+2}{\omega^2(r)}  \pr{\pr{\frac{u(r)}{\cosh(r)}}'}^2 \Bigg)
    dr.
    \end{align*}
    In particular, $Q_2(u)\ge 0$ and $Q_2(u)=0$ if and only if $u\equiv 0.$
\end{prop}

\begin{proof}
    When $m=2,$ by \eqref{eq:Qm-another},
    \begin{align*}
    Q_2(u)
    = \int_0^\infty \pr{
    \frac 1\omega (u'')^2
    + \pr{\frac 2{\omega^2} + \frac{4}\omega}(u')^2
    + \frac{1}{\omega}\pr{-5+\frac 8\omega + \frac{32}{\omega^2}}u^2
    }dr.
    \end{align*}
    We write $u(r)=c(r)\cdot v(r)$ where $c(r):=\cosh(r).$
    If we further write $s(r):=\sinh(r),$ it follows that
    \begin{align*}
    u&=cv,\\
    u'&= cv'+sv,\text{ and}\\
    u''&= cv'' + 2sv' + cv.
    \end{align*}
    Therefore,
    \begin{align*}
    Q_2(u)
    =&\int_0^\infty
    \pr{
        \frac 1\omega\pr{cv''+2sv'+cv}^2
        + \pr{\frac 2{\omega^2}+\frac 4\omega}\pr{cv'+sv}^2
        + \pr{-\frac 5\omega+\frac 8{\omega^2}+\frac{32}{\omega^3}}c^2v^2
    }dr\\
    =& 
    \int_0^\infty 
    \pr{
        \frac{c^2}{\omega}\pr{v''}^2
        + \pr{\frac{4s^2+4c^2}\omega + \frac{2c^2}{\omega^2}}\pr{v'}^2
        + \pr{\frac{4s^2-4c^2}\omega + \frac{2s^2+8c^2}{\omega^2} + \frac{32c^2}{\omega^3}}v^2
    }dr\\
    &+\int_0^\infty \pr{
        \frac{4sc}\omega v''v'
        + \frac{2c^2}\omega v''v
        + \pr{\frac{12sc}{\omega} + \frac{4sc}{\omega^2}}v'v
    }dr.
    \end{align*}
    Integration by parts and using $c^2-s^2=1$ give
    \begin{align*}
    \int_0^\infty \frac{4sc}\omega v''v'\,dr
    = \int_0^\infty \frac{-2s^2-4}{\omega^2} \pr{v'}^2\, dr
    \end{align*}
    and
    \begin{align*}
    \int_0^\infty \frac{2c^2}\omega v''v\,dr
    = \int_0^\infty -\frac{2c^2}\omega \pr{v'}^2\, dr
    + \int_0^\infty \frac{4sc}{\omega^2}v'v\,dr.
    \end{align*}
    Combining the final term with the original $v'v$-term and integrating them by parts gives
    \begin{align*}
    \int_0^\infty \pr{\frac{12sc}{\omega} + \frac{4sc}{\omega^2} + \frac{4sc}{\omega^2}}v'v\,dr
    =\int_0^\infty 
    \pr{
     \frac{2s^2-16}{\omega^2}
    + \frac{16s^2}{\omega^3}
    }
    v^2\,dr.
    \end{align*}
    Combining all of these, we get that in the integral, the coefficient of $\pr{v''}^2$ is $c^2/\omega,$ 
    the coefficient of $\pr{v'}^2$ is
    \begin{align*}
    \pr{\frac{4s^2+4c^2}\omega + \frac{2c^2}{\omega^2}}
    + \frac{-2s^2-4}{\omega^2} 
    + \frac{-2c^2}\omega
    = \frac{18s^2c^2+2}{\omega^2},
    \end{align*}
    and the coefficient of $v^2$ is
    \begin{align*}
    \pr{
    \frac{2s^2-16}{\omega^2}
    + \frac{16s^2}{\omega^3}
    }
    + \pr{\frac{4s^2-4c^2}\omega + \frac{2s^2+8c^2}{\omega^2} + \frac{32c^2}{\omega^3}}
    =0.
    \end{align*}
    The simplifications of the coefficients of $\pr{v'}^2$ and $v^2$ are straightforward and use the relation $\omega=2c^2+s^2=3s^2+2.$
    Thus, the formula for $Q_2$ and the non-negativity follow.
    
    Finally, note that if $Q_2(u)=0,$ then $u(r)=c\cdot\cosh r$ for some $c\in\bb R.$
    Since $u$ has compact support, this implies $c=0$ and the rigidity follows.
\end{proof}

\begin{proof}
[Proof of Theorem~\ref{thm:H-stability}]
Combining the conclusions after \eqref{eq:Qm-another}, Propositions~\ref{prop:H-stable m=1}, and~\ref{prop:H-stable m=2}  proves Theorem~\ref{thm:H-stability}. 
\end{proof}

\subsection{Instability of $F^{pq}$}
\label{sec:Ham-instab}
In this section, we will write down an explicit Hamiltonian variation on~$\td F^{pq}$ and its second variation following the derivation of \eqref{eq:Q-f-21}. 
In this section, we denote the image of $\td F^{pq}$ by $\Sigma,$ on which we recall that $\omega(r)=p\cosh^2 r+q\sinh^2 r$.

Given a smooth function $f$ with compact support defined on $\td F^{pq},$ from Section~\ref{sec:M-geometry}, we know
\begin{align*}
\n f
&= \frac 1{2(p-q)\omega}f_\theta \td F^{pq}_\theta
+ \frac{pq}{2(p-q)\omega}f_r \td F^{pq}_r,\\
\pair{J\n f,\h}
&= \ppair{\frac 1{2(p-q)\omega}f_\theta \N_1
+ \frac{pq}{2(p-q)\omega}f_r \N_2, \frac 1{2\omega}\N_1}
= \frac{f_\theta}{4(p-q)\omega^2}\cdot |\N_1|^2
= \frac{1}{2\omega} f_\theta,\\
\D f
&= \frac 1{2(p-q)\omega}\pr{f_{\theta\theta}+pq\,f_{rr}},\text{ and}\\
\pair{\h, A(\n f,\n f)}
&= \ppair{\frac 1{2\omega}\N_1, \pr{\frac 1{2(p-q)\omega}f_\theta}^2 \cdot \frac 1\omega \pr{(p-q)\omega+pq}\N_1
+ \pr{\frac{pq}{2(p-q)\omega} f_r}^2\cdot \pr{\frac{-1}\omega \N_1}
}\\
&= \frac{(p-q)\omega+pq}{4(p-q)\omega^3}f_\theta^2
- \frac{p^2q^2}{4(p-q)\omega^3}f_r^2.
\end{align*}
Thus, since the volume form of $\td F^{pq}$ is 
$\dfrac{2(p-q)\omega}{\sqrt{pq}} d\theta\,dr,$
it follows that
\begin{equation}\label{eq:Q-f-pq}
\begin{split}
\QA(f)
&= \int_\Sigma
\pr{|\D f|^2 + \pair{J\n f,\h}^2 - 2\pair{\h, A(\n f,\n f)}}\,dx\\
&= \int_{-\infty}^\infty \int_0^{2\pi}
\Bigg(
\frac 1{4(p-q)^2\omega^2} \pr{f_{\theta\theta}+pq\,f_{rr}}^2
+ \frac 1{4\omega^2} f_\theta^2\\
&\hspace{2.2cm}- 2\pr{\frac{(p-q)\omega+pq}{4(p-q)\omega^3}f_\theta^2
- \frac{p^2q^2}{4(p-q)\omega^3}f_r^2}
\Bigg) \frac{2(p-q)\omega}{\sqrt{pq}}\,d\theta\,dr\\
&= \frac 1{\sqrt{pq}}\int_{-\infty}^\infty \int_0^{2\pi}
\pr{
\frac{\pr{f_{\theta\theta}+pq\,f_{rr}}^2}{2(p-q)\omega}
- \pr{\frac{p-q}{2\omega} + \frac{pq}{\omega^2}}f_\theta^2
+ \frac{p^2q^2}{\omega^2}f_r^2
}d\theta\,dr.
\end{split}
\end{equation}

We will consider $f$ of the form $f(r,\theta)=u(r)\cdot \cos m\theta$ for some $m\in\bb N$ where $u$ is a smooth function with compact support.
For such $u,$ \eqref{eq:Q-f-pq} and direct computations imply
\begin{align}\label{eq:Q-u}
\QA(u\cos m\theta)
= \frac \pi {\sqrt{pq}}\int_{-\infty}^\infty 
\pr{
\frac{\pr{-m^2u+pqu''}^2}{2(p-q)\omega}
- \pr{\frac{p-q}{2\omega} + \frac{pq}{\omega^2}}m^2u^2
+ \frac{p^2q^2}{\omega^2}(u')^2
}dr.
\end{align}
We will use this formula to deal with the cylinder case and M\"obius case separately.

\begin{thm}
\label{thm:H-instability-1}
    Let $(p,q)$ be a pair of positive coprime integers with $p>q$.
    Then the Hamiltonian stationary Lagrangian shrinker $\td F^{pq}$ is Hamiltonian unstable.
\end{thm}

Recall that $\td F^{pq}=F^{pq}$ unless $p$ is even and $q$ is odd.

\begin{proof}
    Fix an even non-negative function $\chi$ with compact support on $\bb R$ such that 
    \begin{align}\label{eq:cutoff}
    \chi(x) \begin{cases}
        =1 &\text{for }|x|\le 1\\
        \in[0,1] &\text{for }|x|\in(1,2)\\
        =0 &\text{for }|x|\ge 2
    \end{cases}
    \end{align}
    and consider $u_R(r):=\chi(r/R)$ for $R\ge 1$ and $r\in\bb R.$
    Note that both  $u_R(r)$ and $\omega (r)$ are even functions. Then \eqref{eq:Q-u} implies
    \begin{align*}
    \QA(u_R\cos\theta)
    = \frac {2 \pi} {\sqrt{pq}}\int_0^\infty 
    \pr{
    \frac{\pr{-u_R+pqu_R''}^2}{2(p-q)\omega}
    - \pr{\frac{p-q}{2\omega} + \frac{pq}{\omega^2}}u_R^2
    + \frac{p^2q^2}{\omega^2}(u_R')^2
    }dr.
    \end{align*}
    Note that for any $R,$
    $u_R'(r)=\dfrac 1R \chi'\pr{\dfrac rR}$
    and $u_R''(r)=\dfrac 1{R^2} \chi''\pr{\dfrac rR},$
    and hence
    \begin{align*}
    \abs{\frac{\pr{-u_R+pqu_R''}^2}{2(p-q)\omega}
    - \pr{\frac{p-q}{2\omega} + \frac{pq}{\omega^2}}u_R^2
    + \frac{p^2q^2}{\omega^2}(u_R')^2}
    \le C\pr{\frac 1\omega + \frac 1{\omega^2}}
    \end{align*}
    for some $C<\infty$ that depends only on $p,q,$ and $\chi.$
    Since $1/\omega+1/\omega^2$ is integrable, the pointwise convergence $u_R\to 1,$ $u_R'\to 0,$ and $u_R''\to 0$ implies
    \begin{align*}
    \lim_{R\to\infty} \QA(u_R\cos\theta)
    &= \frac {2\pi}{\sqrt{pq}}\int_0^\infty 
    \pr{
    \frac{1}{2(p-q)\omega}
    - \frac{p-q}{2\omega} - \frac{pq}{\omega^2}
    }dr
    = \frac{2\pi}{\sqrt{pq}}\int_0^\infty 
    \pr{
    \frac{1-(p-q)^2}{2(p-q)\omega}
    - \frac{pq}{\omega^2}
    }dr
    \end{align*}
    by the dominated convergence theorem.
    This is a negative number for any $p>q>0.$
    Thus, there exists $R\in(0,\infty)$ such that $\QA(u_R\cos\theta)<0$ and the conclusion follows.
\end{proof}

Next, we deal with the M\"obius case.
Note that a function of the form $f(r,\theta)=u(r)\cdot\cos m\theta$ is well-defined on $F^{pq}$ (where $p$ is even and $q$ is odd) if and only if $u$ and $m$ are simultaneously even or odd.

\begin{thm}
\label{thm:H-instability-2}
    For any even $p$ and odd $q$ with $(p,q)\neq (2,1),$ the Hamiltonian stationary Lagrangian M\"obius shrinker $F^{pq}$ is Hamiltonian unstable.
\end{thm}

\begin{proof}
    We define $u_R:=\chi(r/R)$ for $R\ge 1$ and $r\in\bb R$ where $\chi$ is a fixed non-negative even function satisfying \eqref{eq:cutoff}.
    Then applying \eqref{eq:Q-u} for $m=2$, the equivalence relation $(\theta+\pi,-r)\sim(\theta,r)$ and $\chi$ being an even function imply
    \begin{align*}
    \QA(u_R\cos 2\theta)
    = \frac {\pi}{\sqrt{pq}}\int_0^\infty 
    \pr{
    \frac{\pr{-4u_R+pqu_R''}^2}{2(p-q)\omega}
    - \pr{\frac{p-q}{2\omega} + \frac{pq}{\omega^2}}\cdot 4u_R^2
    + \frac{p^2q^2}{\omega^2}(u_R')^2
    }dr.
    \end{align*}
    The integrand is again uniformly bounded by $C(1/\omega+1/\omega^2)$ for some $C<\infty,$ so by the dominated convergence theorem and the pointwise convergence $u_R\to 1,$ $u_R'\to 0,$ and $u_R''\to 0,$
    \begin{align}\label{eq:Q-lim}
    \lim_{R\to\infty}
    \QA(u_R\cos 2\theta)
    = \frac {\pi}{\sqrt{pq}}\int_0^\infty 
    \pr{
    \frac{16}{2(p-q)\omega}
    - 4\pr{\frac{p-q}{2\omega} + \frac{pq}{\omega^2}}
    }dr.
    \end{align}
    The rest will be dealt with in two cases based on $p-q.$

    First, assume $p-q\ge 2.$
    In this case, the integral in \eqref{eq:Q-lim} is 
    \begin{align*}
    \frac {\pi}{\sqrt{pq}}\int_0^\infty 
    \pr{
    \frac{8-2(p-q)^2}{(p-q)\omega}
    - \frac{4pq}{\omega^2}
    }dr,
    \end{align*}
    which is a negative number.
    Therefore, there exists $R\in(0,\infty)$ such that
    $\QA(u_R\cos 2\theta)<0,$
    and the conclusion follows.

    Next, we assume $p-q=1.$
    That is, $q=p-1$ with $p\ge 4$ since $p\neq 2$ and $p$ is even.
    In this case, the integral in \eqref{eq:Q-lim} is 
    \begin{align}\label{eq:neg-in-app}
    \frac {\pi}{\sqrt{p(p-1)}} \int_0^\infty 
    \pr{\frac 6\omega - \frac{4p(p-1)}{\omega^2}}dr.
    \end{align}
    This integral is also negative, but not in an obvious way as in the previous cases, so we include a proof in Appendix~\ref{sec:app} based on standard integral formulas.
    The negativity of the integral then finishes the proof in the case when $p=q+1\ge 4$ as it implies that there exists $R\in(0,\infty)$ such that
    $\QA(u_R\cos 2\theta)<0.$
\end{proof}

Combining Theorems~\ref{thm:H-instability-1} and~\ref{thm:H-instability-2}, we know that any finite-cover of $F^{pq}$ is Hamiltonian unstable when $(p,q)\neq (2,1).$
The two theorems also include the case for any multi-cover of $F^{21}.$
We single out the statement in the following corollary.
We use $F^n\colon \bb S^1\times\bb R/\sim\,\to\bb C^2$ given by
    \begin{align*}
    F^n(\theta,r)
    = \pr{e^{i\cdot 2n\theta}\cosh(r), \sqrt 2 e^{-i\cdot n\theta}\sinh(r)}
    \end{align*}
to parametrize an $n$-cover of $F^{21}$ when $n$ is odd and we use $F^n:=\td F^{2k\,k}$ to parametrize a $2k$-cover of $F^{21}$ when $n=2k$ is even.

\begin{cor}
\label{cor:H-instability-3}
    For any $n\ge 2,$ the shrinker $F^n\colon \bb S^1\times\bb R/\sim\,\to\bb C^2$ 
    is Hamiltonian unstable.
\end{cor}

\begin{proof}
    Note that in the proof of Theorems~\ref{thm:H-instability-1} and~\ref{thm:H-instability-2}, the property that $p$ and $q$ are coprime is not used.
    Thus, applying the calculation to $p=2n$ and $q=n$ with $n\ge 2$ finishes the argument.
\end{proof}

\begin{remark}
    Similar arguments to the proofs of Theorems~\ref{thm:H-instability-1} and~\ref{thm:H-instability-2} also prove the Hamiltonian instability of the expanders constructed in \cite{LW09}. 
    The examples include  $\td E^{pq}$ for any positive coprime integers 
    $p>q$ and its quotient $E^{pq}$ for $p$ odd and $q$ even, where
    $\td E^{pq}\colon \bb S^1\times \bb R\to \bb C^2$ is defined by
    $\td E^{pq}(\theta,r)=\pr{\sqrt{\frac{2(p-q)}p} e^{ip\theta}\sinh(r), \sqrt{\frac{2(p-q)}q} e^{-iq\theta}\cosh(r)}$ 
    and $E^{pq}\colon (\bb S^1\times\bb R)/\sim\,\to\bb C^2$ with $(\theta+\pi,-r)\sim(\theta,r)$ when $p$ odd and $q$ even.
\end{remark}

\section{\bf Hamiltonian stability of the family of compact shrinkers}
\label{sec:LW-cpt}

\subsection{The Lee--Wang family of compact shrinkers}
Let $p\ge q$ be positive coprime integers. 
The torus $\mathcal T_{q,p}$ of Castro--Lerma \cite{CL10} and Lee--Wang \cite{LW10} is parametrized by $\td\Psi\colon [0, 2\pi]\times[0,2\pi]\to\bb C^2$ where
\begin{align}\label{eq:psi-cyl-parametrization}
	\td\Psi^{pq}(\theta,r)
	=\pr{
	\sqrt{\frac{2(p+q)}{p}}\,e^{ip\theta}\cos r,
	\sqrt{\frac{2(p+q)}{q}}\,e^{iq\theta}\sin r
	}.
\end{align}
Here, we use the parametrization given in \cite{CL10}*{Remark~5}, 
\footnote{Based on our shrinker convention $\h=-x^\perp/2,$ one should take $a=-1/4$ in \cite{CL10}, where the authors defined the mean curvature to be the half of $\tr A.$}
which identifies the constructions in \cite{CL10} with the ones in \cite{LW10}*{Proposition~2.1}.
We remark that these surfaces are related to some minimal surfaces constructed in \cite{L70}.

There are different types of symmetries.
When $p$ and $q$ are both odd, 
\begin{align*}
\td\Psi(\theta,r)
= \td\Psi(\theta+\pi, r+\pi).
\end{align*}
When $p$ is even and $q$ is odd,
\begin{align*}
\td\Psi(\theta,r)
= \td\Psi(\theta+\pi, -r).
\end{align*}
When $p$ is odd and $q$ is even,
\begin{align*}
\td\Psi(\theta,r)
= \td\Psi(\theta+\pi, \pi-r).
\end{align*}
Thus, for $(\theta,r)\in[0,2\pi]^2,$ we define an equivalence relation
\begin{align}\label{eq:psi-quotient}
(\theta,r)\sim\begin{cases}
(\theta+\pi, r+\pi)&\text{if }p\text{ and }q\text{ are odd}\\
(\theta+\pi, -r)&\text{if }p\text{ is even and }q\text{ is odd}\\
(\theta+\pi, \pi-r)&\text{if }p\text{ is odd and }q\text{ is even}
\end{cases}.
\end{align}
This then leads to an immersion
\begin{align*}
\Psi^{pq}\colon [0,2\pi]\times[0,2\pi]/\sim\,\to\bb C^2
\end{align*}
obtained from \eqref{eq:psi-cyl-parametrization}.
When $p$ and $q$ have different parities, $\Psi^{pq}$ then defines a Klein bottle.
Note that $\Psi^{pq}$ is not embedded unless $(p,q)=(1,1)$ which leads to the Clifford torus. 
We note that the Clifford torus $\Psi^{11}$ is Hamiltonian stable by \cite{O93}*{Theorem~4.1}.

Fix $p$ and $q.$
There are locally defined tangent vectors
\begin{align*}
\Psi^{pq}_\theta
&= \pr{
    i\sqrt{2p(p+q)}\,e^{ip\theta}\cos r,
	i\sqrt{2q(p+q)}\,e^{iq\theta}\sin r
}
\text{ and}\\
\Psi^{pq}_r
&= \pr{
    -\sqrt{\frac{2(p+q)}{p}}\,e^{ip\theta}\sin r,
	\sqrt{\frac{2(p+q)}{q}}\,e^{iq\theta}\cos r
}.
\end{align*}
The Lagrangian condition allows us to obtain localled defined normal vectors
\begin{align*}
\N_1=J\Psi^{pq}_\theta
&= \pr{
    -\sqrt{2p(p+q)}\,e^{ip\theta}\cos r,
	-\sqrt{2q(p+q)}\,e^{iq\theta}\sin r
}
\text{ and}\\
\N_2=J\Psi^{pq}_r
&= \pr{
    -i\sqrt{\frac{2(p+q)}{p}}\,e^{ip\theta}\sin r,
	i\sqrt{\frac{2(p+q)}{q}}\,e^{iq\theta}\cos r
}.
\end{align*}
Straightforward calculations lead to 
\begin{align*}
g:= {\Psi^{pq}}^*g_{\rm euc}
= 2(p+q)\omega(r)\, d\theta^2
+ \frac{2(p+q)}{pq}\omega(r)\, dr^2
\end{align*}
where $\omega(r)=p\cos^2 r+q\sin^2 r,$ and
\begin{align*}
A_{\theta\theta}
&= \frac 1{\omega(r)} \pr{p^2\cos^2r + q^2\sin^2r}\N_1=\frac 1{\omega(r)} \pr{(p+q)\omega(r)-pq}\N_1,\\
A_{rr}&
= \frac {1}{\omega(r)} \, \N_1,\,\,\text{ and }\,\,
A_{\theta r}
= \frac {pq}{\omega(r)}\, \N_2
\end{align*}
where $A(Y,Z)=\n^\perp_Y Z$ is the second fundamental form of the immersion $\Psi^{pq}.$
Combining these implies that the mean curvature vector of $\Psi^{pq}$ is 
\begin{align*}
\h = \tr_g A
= -\frac 12 {\Psi^{pq}}^\perp
& = \frac 1{2 \omega} \N_1.
\end{align*}

\subsection{Instability of $\Psi^{pq}$}
It is known that $\Psi^{11}$ is Hamiltonian stable \cite{O93}*{Theorem~4.1}. 
For other $\Psi^{pq}$'s, we will write down an explicit Hamiltonian variation and compute its second variation following the same structure in Section~\ref{sec:Ham-instab}.
We will also show the instability for multi-covers of $\Psi^{11}.$
In this section, we denote the image of $\td\Psi^{pq}$ by $\Sigma,$ on which we recall that $\omega(r)=p\cos^2 r+q\sin^2 r$.

Given a smooth function $f$ with compact support defined on $\td\Psi^{pq},$ we obtain
\begin{align*}
	\n f
	&=\frac{1}{2(p+q)\omega}f_\theta \td\Psi^{pq}_\theta
	+\frac{pq}{2(p+q)\omega}f_r\td\Psi^{pq}_r,\\
	\pair{J\n f,\h}
	&=\ppair{\frac{1}{2(p+q)\omega}f_\theta \N_1
	+\frac{pq}{2(p+q)\omega}f_r\N_2, \frac 1{2\omega}\N_1}
    =\frac{1}{2\omega}f_\theta,\\
	\D f
	&=\frac{1}{2(p+q)\omega}\pr{f_{\theta\theta}+pq f_{rr}},\text{ and}\\
	\pair{\h,A(\n f,\n f)}
	&=\ppair{\frac 1{2\omega}\N_1, \pr{\frac 1{2(p+q)\omega}f_\theta}^2 \cdot \frac 1\omega \pr{(p+q)\omega-pq}\N_1
    + \pr{\frac{pq}{2(p+q)\omega} f_r}^2\cdot \frac{1}\omega \N_1
    }\\
    &=\frac{(p+q)\omega-pq}{4(p+q)\omega^3} f_\theta^2
	+\frac{p^2q^2}{4(p+q)\omega^3} f_r^2.
\end{align*}
Thus, since the volume for is $\dfrac{2(p+q)\omega}{\sqrt{pq}}\,d\theta\,dr,$ the second variation is given by
\begin{equation}\label{eq:Q-f-compact-pq}
	\begin{split}
		\QA(f)
		&=\int_{\Sigma}
		\pr{|\D f|^2+\pair{J\n f,\h}^2-2\pair{\h,A(\n f,\n f)}}\,dx\\
        &= \int_{0}^{2\pi} \int_0^{2\pi}
        \Bigg(
        \frac 1{4(p+q)^2\omega^2} \pr{f_{\theta\theta}+pq\,f_{rr}}^2
        + \frac 1{4\omega^2} f_\theta^2\\
        &\hspace{2.2cm}- 2\pr{\frac{(p+q)\omega-pq}{4(p+q)\omega^3}f_\theta^2
        + \frac{p^2q^2}{4(p+q)\omega^3}f_r^2}
        \Bigg) \frac{2(p+q)\omega}{\sqrt{pq}}\,d\theta\,dr\\
		&=\frac{1}{\sqrt{pq}}\int_0^{2\pi}\int_0^{2\pi}
		\Bigg(
		\frac{(f_{\theta\theta}+pq f_{rr})^2}{2(p+q)\omega}
		-\left(\frac{p+q}{2\omega}-\frac{pq}{\omega^2}\right) f_\theta^2
		-\frac{p^2q^2}{\omega^2}f_r^2
		\Bigg)\,d\theta\,dr.
	\end{split}
\end{equation}

We will consider $f$ of the form $f(r,\theta)=u(r)$, where $u$ is smooth and $2\pi$-periodic.
Then \eqref{eq:Q-f-compact-pq} implies
\begin{equation}\label{eq:Q-u-compact-pq}
	\begin{split}
		\QA(u)
		=\frac{2\pi}{\sqrt{pq}}\int_0^{2\pi}
		\Bigg(
		&\frac{(pq u'')^2}{2(p+q)\omega}
		-\frac{p^2q^2}{\omega^2}(u')^2
		\Bigg)\,dr.
	\end{split}
\end{equation}
We will use this formula to deal with variations on $\Psi^{pq}.$

\begin{thm}
\label{thm:H-instability--compact-1}
    Let $(p,q)$ be a pair of positive coprime integers with $p>q$.
    Then the Hamiltonian stationary Lagrangian shrinker $\Psi^{pq}$ is Hamiltonian unstable.
\end{thm}

\begin{proof}
    First, suppose $p$ and $q$ are both odd.
    Consider $u(r)=\sin 2r,$ which descend to $\Psi^{pq}$ based on~\eqref{eq:psi-quotient}.
    Then~\eqref{eq:Q-u-compact-pq} implies
    \begin{align}\label{eq:neg-in-app-2}
    \QA(u)
    = \frac{2\pi}{\sqrt{pq}}\int_0^{2\pi}
		\Bigg(
		&\frac{16p^2q^2}{2(p+q)}\cdot \frac{\sin^22r}{p\cos^2r+q\sin^2r}
		-4p^2q^2 \frac{\cos^22r}{(p\cos^2r+q\sin^2r)^2}
		\Bigg)\,dr.
    \end{align}
    Second, suppose $p$ is even and $q$ is odd.
    Consider $u(r)=\cos r,$ which descend to $\Psi^{pq}$ based on~\eqref{eq:psi-quotient}.
    Then~\eqref{eq:Q-u-compact-pq} implies
    \begin{align}\label{eq:neg-in-app-3}
    \QA(u)
    = \frac{2\pi}{\sqrt{pq}}
    \int_0^{2\pi}
    \pr{
    \frac{p^2q^2}{2(p+q)}
    \cdot \frac{\cos^2r}{p\cos^2r+q\sin^2r}
    - p^2q^2 \frac{\sin^2r}{(p\cos^2r+q\sin^2r)^2}
    }dr
    \end{align}
    Finally, suppose $p$ is odd and $q$ is even.
    Consider $u(r)=\sin r,$ which descend to $\Psi^{pq}$ based on~\eqref{eq:psi-quotient}.
    Then~\eqref{eq:Q-u-compact-pq} implies
    \begin{align}\label{eq:neg-in-app-4}
    \QA(u)
    = \frac{2\pi}{\sqrt{pq}}
    \int_0^{2\pi}
    \pr{
    \frac{p^2q^2}{2(p+q)}
    \cdot \frac{\sin^2r}{p\cos^2r+q\sin^2r}
    - p^2q^2 \frac{\cos^2r}{(p\cos^2r+q\sin^2r)^2}
    }dr
    \end{align}
    All of these integrals are standard finite integrals of trigonometric functions.
    We prove their negativity in Appendix~\ref{sec:app}. 
    This completes the proof.
\end{proof}

Theorem~\ref{thm:H-instability--compact-1} particularly implies that any multi-cover over $\Psi^{pq}$ is also Hamiltonian unstable.
It remains to look at multi-covers of $\Psi^{11}.$
For any $n\in\bb N,$ we consider $F^n\colon [0,\pi]\times[0,2\pi]/\sim\,\to\bb C^2$ by
\begin{align*}
F^n(\theta,r)
= \pr{2e^{i n\theta}\cos r, 2e^{i n\theta}\sin r}
\end{align*}
where $(\pi, r)\sim(0,r+n\pi)$ mod $2\pi$ in the second factor.
This gives the $n$-cover of the Clifford torus.

\begin{thm}
\label{thm:H-instability-compact-2}
    For any $n\ge 2,$ the Hamiltonian stationary Lagrangian shrinker $\Psi^n$ is Hamiltonian unstable.
\end{thm}

\begin{proof}
    First, suppose $n$ is even. 
    We apply \eqref{eq:Q-u-compact-pq} to $u(r)=\cos r$ and get
    \begin{align*}
    \QA(u)
    = \frac\pi n \int_0^{2\pi}\pr{
    \frac{n^4}{4n} \cdot \frac{\cos^2 r}{n}
    - \frac{n^4}{n^2}\sin^2 r
    }dr
    = -\frac{3\pi^2 n}4<0.
    \end{align*}
    Thus, $F^n$ is unstable.
    
    Next, suppose $n$ is odd.
    Then $f(\theta,r)=\cos(\theta+r)$ is a valid test function.
    Thus, applying \eqref{eq:Q-f-compact-pq} leads to
    \begin{align*}
    \QA(f)
    &= \frac 1n \int_0^{2\pi} \int_0^\pi 
    \pr{
    \frac{(-f-n^2f)^2}{4n^2}
    - \frac{n^4}{n^2}f_r^2
    }d\theta\,dr\\
    &= \frac 1n \int_0^{2\pi} \int_0^\pi 
    \pr{
    \frac{(1+n^2)^2}{4n^2}\cos^2(\theta+r)
    - n^2 \sin^2(\theta+r)
    }d\theta\,dr\\
    &= \frac{\pi^2}n\pr{
    \frac{(1+n^2)^2}{4n^2}-n^2
    }
    = \frac{\pi^2}{4n^3}\pr{-3n^4+2n^2+1}<0
    \end{align*}
    for $n\ge 3.$
    This finishes the proof.
\end{proof}

\section{\bf Classification of Hamiltonian stable Lagrangian shrinkers}
\label{sec:classify-H-stable}

We combine all the results in Sections~\ref{sec:LW-AC} and~\ref{sec:LW-cpt} to complete the proof of Theorem~\ref{thm:H-stable-classification}.
The only additional case to deal with is a finite-cover over the round cylinder.

\begin{proof}
    [Proof of Theorem~\ref{thm:H-stable-classification}]
    It suffices to check the shrinkers in Theorem~\ref{thm:CL-classification}.
    The flat plane is stable, and by \cite{M95}*{Proposition~1}, the round cylinder is Hamiltonian stable.
    For the family $F^{pq}$'s and their finite-covers, by Theorems~\ref{thm:H-stability}, \ref{thm:H-instability-1}, \ref{thm:H-instability-2}, and Corollary~\ref{cor:H-instability-3}, the only Hamiltonian stable shrinker is $F^{21}.$
    For the family $\Psi^{pq}$'s, by \cite{O93}*{Theorem~4.1}, the Clifford torus $\Psi^{11}$ is Hamiltonian stable, while all the other finite-covers of $\Psi^{pq}$'s are Hamiltonian unstable by Theorems~\ref{thm:H-instability--compact-1} and~\ref{thm:H-instability-compact-2}.
    
    It remains to prove the instability of a multi-cover of the round cylinder. 
    We parametrize such a cover by $C^n\colon [0,2\pi]\times\bb R\to\bb C^2$ where $n\ge 2$ and
    \footnote{Here we compute the second variation using the round cylinder with radius one.}
    \begin{align*}
    C^n(\theta,r)
    = \pr{e^{in\theta},r}.
    \end{align*}
    Direct computations give $g=n^2d\theta^2+dr^2$ and the volume form $n\,d\theta\,dr.$ 
    Hence, using the frame given by $C^n_\theta$ and $C^n_r,$ $A_{\theta\theta}$ is the only non-trivial component of $A,$ and thus, for a given smooth function $f$ with compact support, 
    \begin{align*}
    &\QA(f)\\
    =& \int_{C^n}
    \pr{|\D f|^2 + \pair{J\n f,\h}^2 - 2\pair{\h, A(\n f,\n f)}}\,dx\\
    =& \int_{-\infty}^\infty\int_0^{2\pi}
    \pr{
    \pr{\frac 1{n^2}f_{\theta\theta}+f_{rr}}^2
    + \ppair{\frac 1{n^2}f_\theta\cdot JC^n_\theta, \frac 1n JC^n_\theta}^2
    - 2\ppair{\frac 1n JC^n_\theta, \pr{\frac 1{n^2}f_\theta}^2\cdot nJC^n_\theta}
    }n\,d\theta\,dr\\
    =& n\int_{-\infty}^\infty\int_0^{2\pi} 
    \pr{
    \pr{\frac 1{n^2}f_{\theta\theta}+f_{rr}}^2
    - \frac 1{n^2}f_\theta^2
    }d\theta\,dr.
    \end{align*}
    Taking $f(\theta,r)
    = u(r)\cdot \cos\theta$ leads to 
    \begin{align*}
    \QA(f)
    = \pi n\int_{-\infty}^\infty
    \pr{
    \pr{u''-\frac u{n^2}}^2 - \frac 1{n^2}u^2
    }dr
    = \pi n\int_{-\infty}^\infty
    \pr{
    (u'')^2 + \frac 2{n^2}(u')^2 - \frac{n^2-1}{n^4}u^2
    }dr
    \end{align*}
    where we integrate the $u''u$ term by parts.
    Using $u=u_R(r):=\chi(r/R)$ with $\chi$ satisfying the property in \eqref{eq:cutoff}, we know $u_R'(r)=\dfrac 1R \chi'\pr{\dfrac rR}$ and $u_R''(r)=\dfrac 1{R^2} \chi''\pr{\dfrac rR}.$
    Thus,
    \begin{align*}
    \frac 1{\pi n} 
    \QA(u_R\cos\theta)
    \le R\cdot \pr{
    \frac C{R^4} 
    + \frac 2{n^2}\cdot \frac C{R^2}
    }
    - 2R\cdot \frac{n^2-1}{n^4}
    \end{align*}
    for some $C<\infty$ that depends only on $\chi.$
    Thus, $\QA(u_R\cos\theta)<0$ for $R$ large enough when $n\ge 2.$
    This proves the Hamiltonian instability of $C^n$ when $n\ge 2$ and finishes the proof of the theorem.
\end{proof}

\section{\bf Classification of $F$-stable oriented Lagrangian shrinkers}
\label{sec:F-stable-classificaiotn}

In this section, we prove the following stability inequality for a non-compact shrinker.

\begin{prop}
\label{prop:stab-ineq}
    Let $\Sigma$ be an oriented Lagrangian shrinker with finite entropy in $\bb R^4.$
    If $\Sigma$ is non-compact and $F$-stable, then for any smooth function $u$ with compact support, 
    \begin{align*}
    \int_\Sigma u^2|\h|^2 \,e^{-|x|^2/4}dx
    \le \int_\Sigma |\n u|^2\, e^{-|x|^2/4}dx.
    \end{align*}
\end{prop}

The stability inequality directly implies Theorem~\ref{thm:F-stable-classification}.

\begin{proof}
    [Proof of Theorem~\ref{thm:F-stable-classification}]
    The compact case of Theorem~\ref{thm:F-stable-classification} follows by combining previous work.
    By~\cite{S00} (cf. \cite{CM18}), there does not exist a Lagrangian shrinker with  first Betti number~$b_1$ zero.
    By~\cite{LZ17}, a closed Lagrangian shrinker with $b_1\ge 2$ is Lagrangian $F$-unstable.
    Combining these proves that there is no Lagrangian $F$-stable shrinker that is compact and oriented.
    
    Now suppose $\Sigma$ is non-compact.
    Taking a cutoff function $\chi$ that satisfies~\eqref{eq:cutoff}, applying Proposition~\ref{prop:stab-ineq} to $u=\chi(|x|/R)$, and letting $R\to\infty$ leads to $\h=0$ based on the finite entropy assumption.
    This finishes the proof since a smooth submanifold satisfying $x^\perp=0$ is a plane.
\end{proof}

To prove Proposition~\ref{prop:stab-ineq}, we start from some general discussion on a Lagrangian shrinker.
Recall that a shrinker satisfies the equation
$$\h + \frac{x^\perp}2 = 0.$$
This allows us to apply \cite{S21} to the Gaussian weight $f=|x|^2/2,$ the dimensions $p=m=n,$ and the weighted metric $e^{-f/n}g_{\rm Euc}=e^{-|x|^2/2n}g_{\rm Euc}$ to a Lagrangian shrinker $\Sigma.$ 
Such a Lagrangian shrinker is then an $f$-minimal Lagrangian submanifold in $\bb C^n,$ and \cite{S21}*{Theorem~1.1} implies the following second variation formula
\begin{equation}
\label{eq:Su-formula}
\begin{split}
    Q_F(\xi)
    &= \int_\Sigma \pr{|d\alpha_\xi|^2 + |d^*_f\alpha_\xi|^2 - \ovl{\Ric}_f(\xi)}e^{-|x|^2/4}dx\\
    &= \int_\Sigma \pr{|d\alpha_\xi|^2 + |d^*_f\alpha_\xi|^2 - |\xi|^2}e^{-|x|^2/4}dx
\end{split}
\end{equation}
    in the direction of a smooth vector field $\xi$ with compact support on $\Sigma.$ 
    Here, we follow \cite{S21} and use the convention
    \begin{align*}
    \alpha_\xi(V)
    =\iota_\xi\omega(V)
    = \omega(\xi, V)
    = \pair{J\xi, V}
    \end{align*}
    for any tangent vector $V,$ and
    \begin{align*}
    d^*_f\alpha
    = e^{f/2} d^*\pr{e^{-f/2}\alpha}
    = \pr{d^*+\frac 12\iota_{\n f}}\alpha
    = d^*\alpha + \alpha(x^T).
    \end{align*}
    
    We will show that any $f$-coexact one-form gives an admissible direction for the $F$-stability.
    That is, the corresponding vector field is $L^2$-orthogonal to $\h$ and any translation vector field in the Gaussian weight.
    For the translation vector field $e^\perp,$
    \begin{align*}
    \alpha_{e^\perp}(V)
    = \pair{Je^\perp, V}
    = \pair{Je, V}
    \end{align*}
    so $\alpha_{e^\perp}=d\pair{Je,x}$ and hence $d\alpha_{e^\perp}=0.$
    For the dilation vector field $\h,$
    \begin{align*}
    \alpha_\h(V)
    = \pair{J\h,V}
    = -\frac 12\pair{Jx,V}
    \end{align*}
    so $\alpha_\h = -\lambda|_M$ where 
    $$\lambda=\frac 12\pair{Jx,dx}
    =\frac 12 \pr{x_1dy_1-y_1dx_1+x_2dy_2-y_2dx_2}
    $$ 
    is the Liouville form such that $d\lambda=\omega.$ 
    Hence, $d\alpha_\h=0$ by the Lagrangian property.
    Now consider a compactly supported $f$-coexact one-form $\alpha;$ that is, there exists a two-form $\beta$ and such that $\alpha=d^*_f\beta.$
    This $\alpha$ is an admissible direction for $F$-stability since for $\eta=\alpha_\h$ or $\alpha_{e^\perp},$
    \begin{align*}
    \int_\Sigma\pair{\alpha,\eta}_g e^{-|x|^2/4}dx
    = \int_\Sigma\pair{d^*_f\beta,\eta}_g e^{-|x|^2/4}dx
    = \int_\Sigma\pair{\beta,d\eta}_g e^{-|x|^2/4}dx
    = 0.
    \end{align*}
    Thus, if $\Sigma$ is an $F$-stable shrinker, \eqref{eq:Su-formula} implies
    \begin{align}\label{eq:stab-on-beta}
    \|dd^*_f\beta\|_{L^2_W}
    \ge \|d^*_f\beta\|^2_{L^2_W}
    \end{align}
    for any two-form $\beta,$ where we use $\|\cdot\|_{L^2_W}$ to denote the Gaussian weighted $L^2$-integral on $\Sigma$.
    We will also use $\pair{\cdot,\cdot}_{L^2_W}$ for the Gaussian weighted $L^2$-inner product on $\Sigma.$

\begin{proof}
[Proof of Proposition~\ref{prop:stab-ineq}]
    Consider $\beta=u\,d\V_g$ where $u$ is a smooth function with compact support and $g$ is the induced metric on the shrinker $\Sigma.$
    We look at
    \begin{align*}
    \alpha
    := d^*_f\beta
    = \pr{d^*+\frac 12\iota_{\n f}}\pr{u\,d\V_g}.
    \end{align*}
    Take a local orthonormal frame $\set{e_1,e_2}$ and we get
    \begin{align*}
    d^*\pr{u\,d\V_g}
    = -\sum_j \iota_{e_j}\n_{e_j}\pr{u\,d\V_g}
    = -\sum_j \iota_{e_j}\pr{\n_{e_j}u}d\V_g
    = -\iota_{\n u}\,d\V_g,
    \end{align*}
    so
    \begin{align*}
    \alpha
    = -\iota_{\n u}\,d\V_g
    + \frac u2 \iota_{\n f}d\V_g
    = -\iota_{\n u - \frac u2 \n f}d\V_g.
    \end{align*}
    Therefore,
    \begin{align*}
    \|\alpha\|^2_{L^2_W}
    = \int_\Sigma \abs{\n u-\frac u2\n f}^2 e^{-|x|^2/4}dx
    &= \int_\Sigma \pr{|\n u|^2 - u\pair{\n u,\n f}+ \frac{u^2}4|\n f|^2}e^{-|x|^2/4}dx\\
    &= \int_\Sigma \pr{|\n u|^2 - \frac 12 \pair{\n u^2,\n f}+ \frac{u^2}4 |\n f|^2}e^{-|x|^2/4}dx\\
    &= \int_\Sigma \pr{|\n u|^2 + \frac 12 u^2\mathcal L f+ \frac{u^2}4 |\n f|^2}e^{-|x|^2/4}dx\\
    &= \int_\Sigma \pr{|\n u|^2 + \frac 12 u^2\D f}e^{-|x|^2/4}dx
    \end{align*}
    where we use the drift Laplacian $\mathcal L:=\D - \frac 12\n_{x^T},$ the integration by parts with respect to the Gaussian weight (cf. \cite{CM12}), and $\n f = x^T.$
    Since 
    $$\D f= \frac 12 \D|x|^2= n + \pair{x,\h}= n - 2|\h|^2$$ 
    on $\Sigma,$ using $n=2,$ we get
    \begin{align}\label{eq:alpha-in-H}
    \|\alpha\|^2_{L^2_W}
    = \int_\Sigma \pr{|\n u|^2 +  u^2 - u^2|\h|^2 }e^{-|x|^2/4}dx.
    \end{align}

    To bound $\|\alpha\|^2_{L^2_W}$ from below, note that for any compactly supported two-form $\bar{\beta},$ \eqref{eq:stab-on-beta} implies
    \begin{align}\label{eq:beta-upperbound}
    |\pair{\beta, dd^*_f\ovl{\beta}}_{L^2_W}|
    = |\pair{d^*_f\beta, d^*_f\ovl{\beta}}_{L^2_W}|
    \le \|d^*_f\beta\|_{L^2_W}
    \|d^*_f\ovl{\beta}\|_{L^2_W}
    \le \|d^*_f\beta\|_{L^2_W}
    \|dd^*_f\ovl{\beta}\|_{L^2_W}.
    \end{align}
    We will get a bound for $\beta$ from this using the density of the range of $dd^*_f.$
    To this end, suppose $\gamma$ is a $L^2_W$-two-form on $\Sigma$ such that $\pair{\gamma, dd^*_f\ovl\beta}_{L^2_W}=0$ for all compactly supported $\ovl\beta.$
    This implies that $\pair{dd^*_f\gamma, \ovl\beta}_{L^2_W}=0$ for all compactly supported $\ovl\beta.$
    In particular, $\gamma$ is smooth.
    Applying $\ovl\beta = \chi(|x|/R)\gamma$ where $\chi$ satisfies \eqref{eq:cutoff} and letting $R\to\infty$ leads to $d^*_f\gamma=0.$
    If we write $\gamma = v\,d\V_g,$ the equation $d^*_f\gamma=0$ is equivalent to
    \begin{align*}
    e^{f/2} d^*\pr{e^{-f/2}v\,d\V_g}=0,
    \end{align*}
    which means $d\pr{e^{-f/2}v}=0.$
    The connectivity of $\Sigma$ implies $v=c\cdot e^{|x|^2/4}$ for some $c\in\bb R.$
    Thus, the $L^2_W$-property and the fact that $\Sigma$ has infinite volume \cite{LW14}*{Lemma~3.2} implies $c=0.$
    This shows that the $dd^*_f$-image of compactly supported two-forms is dense in the space of $L^2_W$-two-forms.
    The bound \eqref{eq:beta-upperbound} then implies
    \begin{align*}
    \|\beta\|_{L^2_W}
    \le \|d^*_f\beta\|_{L^2_W}.
    \end{align*}
    Combining this with \eqref{eq:alpha-in-H} and $\alpha=d^*_f\beta$ gives
    \begin{align*}
    \int_\Sigma \pr{|\n u|^2 +  u^2 - u^2|\h|^2 }e^{-|x|^2/4}dx
    \ge \|u\,d\V_g\|_{L^2_W}^2
    = \int_\Sigma u^2\, e^{-|x|^2/4}dx.
    \end{align*}
    This implies the desired stability inequality.
\end{proof}

We remark that although \eqref{eq:beta-upperbound} still holds when $\Sigma$ is a compact shrinker, the density argument that follows does not apply, and in fact, the kernel does contain a non-trivial element $e^{|x|^2/4}d\V_g.$
We thus directly use previously known results to deal with the compact case in the proof of Theorem~\ref{thm:F-stable-classification}.

\section{\bf $F$-instability of the other Lee--Wang shrinkers}
\label{sec:index-form}

Theorem~\ref{thm:F-stable-classification} classifies oriented $F$-stable Lagrangian shrinker in $\bb R^4.$
Many of the shrinkers in the family $F^{pq}$'s and $\Psi^{pq}$'s are not oriented. 
Thus, we prove their $F$-instability in Sections~\ref{sec:pq-neq-21} and~\ref{sec:pq-Psi} except $F^{21},$ which is $F$-stable by \cite{BLZ}.
Combining all of these proves Theorem~\ref{thm:main-4}, which we briefly describe as follows.

\begin{proof}
    [Proof of Theorem~\ref{thm:main-4}]
    By \cite{BLZ}*{Theorem~1.2}, $F^{21}$ is $F$-stable.
    By Theorem~\ref{thm:F-instability}, $F^{pq}$ is $F$-unstable for $(p,q)\neq(2,1).$
    By Theorem~\ref{thm:F-instability-cpt}, all $\Psi^{pq}$'s are $F$-unstable.
    This concludes the proof. 
\end{proof}

We prove Theorem~\ref{thm:F-instability} in Section~\ref{sec:pq-neq-21} and Theorem~\ref{thm:F-instability-cpt} in Section~\ref{sec:pq-Psi}.
We also prove the instability of $\td F^{21}$ based on the suggestion in \cite{BLZ}*{Remark~7.3} concretely in Section~\ref{sec:pq-eq-21}.
Before doing these, we demonstrate a simple calculation that will make the $F$-instability test easier.

\begin{lemma}
\label{lem:integral-of-phiH}
    Let $\Sigma$ be a two-dimensional shrinker with finite entropy.
    If $\varphi$ is a smooth function on $\Sigma$ such that $\varphi\h\in S_\Sigma,$
    then
    \begin{align*}
    4\pi\, Q_F(\varphi\h)
    = \int_\Sigma \pr{|\n\varphi|^2 - \varphi^2}|\h|^2 e^{-|x|^2/4}\,dx.
    \end{align*}
\end{lemma}

\begin{proof}
    We recall the Jacobi operator $L$ which acts on $V\in C^\infty(N\Sigma)$ by
    \begin{align*}
    L V
    = \D^\perp V - \frac 12\n_{x^T}^\perp V
    + g^{ik}g^{j\ell} \pair{A_{ij}, V}A_{k\ell}
    + \frac 12 V,
    \end{align*}
    which implies
    \begin{align*}
    Q_F(V)=-\int_\Sigma\pair{V,L V}\,e^{-|x|^2/4}dx
    \end{align*}
    if the integral is finite.

    The key identity that simplifies the calculation is $L\h=\h;$ see \cite{CM12, AS13,ALW,LL15}.
    Using this, we derive
    \begin{align*}
    \int_\Sigma \varphi^2|\h|^2 e^{-|x|^2/4}\,dx
    = \int_\Sigma \varphi^2\pair{\h,L \h} e^{-|x|^2/4}\,dx
    =& \int_\Sigma \pr{-\varphi^2|\n^\perp\h|^2
    - 2\varphi\n_{e_j}\varphi\pair{\h,\n^\perp_{e_j}\h}
    }e^{-|x|^2/4}\,dx\\
    &+ \int_\Sigma \varphi^2\pr{g^{ik}g^{j\ell}\pair{A_{ij},\h}\pair{A_{k\ell},\h}
    + \frac 12|\h|^2}e^{-|x|^2/4}\,dx,
    \end{align*}
    where $e_j$'s form a local orthonormal frame.
    This implies
    \begin{align*}
    &\int_\Sigma 
    \pr{2\varphi \n_{e_j}\varphi\pair{\h,\n^\perp_{e_j}\h}
    -\varphi^2 g^{ik}g^{j\ell}\pair{A_{ij},\h}\pair{A_{k\ell},\h}
    - \frac 12\varphi^2|\h|^2} e^{-|x|^2/4}\,dx\\
    =& \int_\Sigma \pr{- \varphi^2|\n^\perp\h|^2 - \varphi^2|\h|^2
    }e^{-|x|^2/4}\,dx.
    \end{align*}
    Thus, we can simplify
    \begin{align*}
    4\pi\, Q_F(\varphi\h)
    =& \int_\Sigma
    \left(|\nabla^\perp (\varphi\h)|^2
        - g^{ik}g^{j\ell} \pair{A_{ij}, \varphi\h}\langle A_{k\ell},\varphi\h\rangle
        -\frac 12 |\varphi\h|^2 \right) e^{-|x|^2/4}\,dx\\
    =&  \int_\Sigma \pr{|\n\varphi|^2|\h|^2 + \varphi^2|\n^\perp\h|^2 
    + 2\varphi\n_{e_j}\varphi\pair{\n_{e_j}^\perp\h,\h}
    }e^{-|x|^2/4}\,dx\\
    &+ \int_\Sigma
    \varphi^2 \left(- g^{ik}g^{j\ell} \pair{A_{ij}, \h}\langle A_{k\ell},\h\rangle
        -\frac 12 |\h|^2 \right) e^{-|x|^2/4}\,dx\\
    =& \int_\Sigma \pr{|\n\varphi|^2|\h|^2 + \varphi^2|\n^\perp\h|^2 - \varphi^2|\n^\perp\h|^2 - \varphi^2|\h|^2
    }e^{-|x|^2/4}\,dx\\
    =& \int_\Sigma \pr{|\n\varphi|^2 - \varphi^2}|\h|^2 e^{-|x|^2/4}\,dx.
    \end{align*}
    This finishes the proof of the lemma.
\end{proof}

\subsection{$F$-instability of $F^{pq}$ when $(p,q)\neq (2,1)$}
\label{sec:pq-neq-21}

We look at a specific test vector field using the cosine function.

\begin{prop}
\label{prop:QVm}
    Let $(p,q)$ be a pair of positive coprime with $p>q.$
    Then for any $m\in\bb N,$ the vector field 
    $$V_m:=\cos(m\theta)\cdot \h$$ 
    lies in $S_{\td F^{pq}},$ where $\h$ is the mean curvature of $\td F^{pq}.$ 
    Moreover,
    \begin{align*}
    4\pi\, Q_F(V_m)
    = \frac{(p-q)^2\pi}{\sqrt{pq}} \int_{-\infty}^\infty
    \pr{\frac{m^2}{2\omega(r)\cdot (p-q)}-1}\cdot e^{-|\td F^{pq}|^2(r)/4}\,dr,
    \end{align*}
    where $|\td F^{pq}|^2(r) = \frac{2(p-q)}p \cosh^2r + \frac{2(p-q)}q \sinh^2r$ only depends on $r.$
\end{prop}

Note that here we consider the immersion $\td F_{pq}$ from the cylinder.
We let $\Sigma$ be the image of $\td F^{pq}.$

\begin{proof}
    Fix $m\in\bb N$ and consider $\varphi_m:=\cos(m\theta).$
    It is straightforward that $V_m=\varphi_m\h\in S_{\td F^{pq}}$ since both $|\cos(m\theta)|$ and $|\h|$ are bounded.
    It follows that 
    \begin{align*}
    |\n\varphi_m|^2
    = g^{\theta\theta}(\varphi_m)_\theta^2
    = \frac 1{2(p-q)\omega} \cdot m^2\sin^2(m\theta)
    \end{align*}
    where we recall $\omega(r) = p\cosh^2r + q\sinh^2r.$
    By direct calculations, 
    \begin{align*}
    |\h|^2
    = \frac{|\N_1|^2}{4\omega^2}
    = \frac{p-q}{2\omega},\,\,\,
    |\td F^{pq}|^2= \frac{2(p-q)}p \cosh^2r + \frac{2(p-q)}q \sinh^2r,
    \end{align*}
    and the volume form of $\td F^{pq}$ is $\dfrac{2(p-q)\omega}{\sqrt{pq}} d\theta\,dr.$
    Combining these, we derive from Lemma~\ref{lem:integral-of-phiH} that
    \begin{align*}
    4\pi\, Q_F(\varphi_m\h)
    &= \int_\Sigma \pr{|\n\varphi_m|^2 - \varphi_m^2}|\h|^2 e^{-|x|^2/4}\,dx\\
    &= \int_{-\infty}^\infty \int_0^{2\pi} 
    \pr{\frac 1{2(p-q)\omega} \cdot m^2\sin^2(m\theta) - \cos^2(m\theta)} \cdot \frac{p-q}{2\omega} 
    \cdot e^{-|\td F^{pq}|^2/4}\cdot\frac{2(p-q)\omega}{\sqrt{pq}}\, d\theta \,dr.
    \end{align*}
    The result now follows from 
    $\int_0^{2\pi} \sin^2(m\theta) = \int_0^{2\pi} \cos^2(m\theta) = \pi$ since $m\in\bb N.$    
\end{proof}

We now prove the family $F^{pq}$ is $F$-unstable for $(p,q)\neq (2,1).$ 
This proves the first part of Theorem~\ref{thm:main-4}.

\begin{thm}
\label{thm:F-instability}
    Let $(p,q)$ be a pair of positive coprime integers with $p>q$ and $(p,q)\neq (2,1).$
    Then the shrinker $F^{pq}$ is $F$-unstable.
\end{thm}

\begin{proof}
    Note that 
    $
    \omega(r)
    = p\cosh^2r + q\sinh^2r
    \ge p\cosh^2r
    \ge p.
    $
    Thus, if
    \begin{align}\label{condition-on-m}
    m^2<2p(p-q),
    \end{align}
    Proposition~\ref{prop:QVm} then implies
    $Q_F(V_m)<0.$

    Next, we verify the orthogonality conditions.
    First, for any $m\in\bb N,$
    \begin{align*}
    \int_\Sigma \pair{\varphi_m\h,\h} e^{-|x|^2/4}\,dx
    &= \int_{-\infty}^\infty \int_0^{2\pi} 
    \cos(m\theta) \cdot \frac{p-q}{2\omega} 
    \cdot e^{-|\td F^{pq}|^2/4}\cdot\frac{2(p-q)\omega}{\sqrt{pq}}\, d\theta \,dr
    = 0.
    \end{align*}
    Second,
    \begin{align*}
    \int_\Sigma \varphi_m\h\, e^{-|x|^2/4}\,dx
    &= \int_{-\infty}^\infty \int_0^{2\pi} 
    \cos(m\theta) \cdot \frac 1{2\omega}\N_1
    \cdot e^{-|\td F^{pq}|^2/4}\cdot\frac{2(p-q)\omega}{\sqrt{pq}}\, d\theta \,dr.
    \end{align*}
    For the two complex coordinates, the $\theta$-parts of the integrals are
    \begin{align*}
    \int_0^{2\pi}
    \cos(m\theta) \cdot e^{ip\theta}\,d\theta
    \,\,\,\text{ and }\,\,\,
    \int_0^{2\pi}
    \cos(m\theta) \cdot e^{-iq\theta}\,d\theta.
    \end{align*}
    Therefore, the vector-valued orthogonality holds if $m\neq p$ and $m\neq q.$

    Finally, we finish the proof by dealing with the two cases based on the parity of $p.$
    
    \noindent
    (1) Suppose $p$ is even.
    This implies $q$ is odd, so $F^{pq}$ is a M\"obius bundle.
    In this case, if we choose $m=2,$ then $V_2$ descends to $F^{pq}.$
    Such $m,p,$ and $q$ satisfy \eqref{condition-on-m}.
    Moreover, since $(p,q)\neq (2,1),$ we know that $p\neq 2$ and $q\neq 2.$
    Thus, $V_2$ satisfies the orthogonality conditions and applying $V_2$ to Proposition~\ref{prop:LL15} proves that $F^{pq}$ is $F$-unstable.

    \noindent
    (2) Suppose $p$ is odd.
    Then $F^{pq}=\td F^{pq}.$
    If $q=1,$ choose $m=2;$
    if $q\ge 2,$ choose $m=1.$
    In both cases, \eqref{condition-on-m} and the orthogonality conditions hold, and hence the instability again follows from Proposition~\ref{prop:LL15}.    
\end{proof}

\begin{remark}
    From the calculations of $J\n f$ in Section~\ref{sec:Ham-instab}, the variations considered in the proof of Theorem~\ref{thm:F-instability} are also Hamiltonian.
    Thus, these shrinkers are also ``Hamiltonian $F$-unstable'' in the sense of  \cite{LL15, Y16, LZ17}.
\end{remark}

\begin{remark}
    The proof of Theorem~\ref{thm:main-4} also implies that all $\td F^{pq}$'s are $F$-unstable for $(p,q)\neq (2,1).$
    The case when $(p,q)=(2,1)$ is dealt with in Section~\ref{sec:pq-eq-21}.
\end{remark}

\subsection{$F$-instability of $\Psi^{pq}$}
\label{sec:pq-Psi}

We follow the same strategy as in Section~\ref{sec:pq-neq-21}.
For each $\Psi^{pq},$ we look at a specific test vector field using the cosine function.

\begin{thm}
	\label{thm:F-instability-cpt}
	Let $(p,q)$ be a pair of positive coprime integers with $p\ge q.$
	Then the shrinker $\Psi^{pq}$ is $F$-unstable.
\end{thm}


\begin{proof}
	[Proof of Theorem~\ref{thm:F-instability-cpt}]
	Based on \cite{LZ17}*{Theorem~1.1}, the Clifford torus $\Psi^{11}$ is (Lagrangian) $F$-unstable, 
    \footnote{\cite{LZ17}*{Theorem~1.1} in fact implies that for any odd $p$ and $q,$ all the tori $\Psi^{pq}$'s are Lagrangian $F$-unstable.}
    so it suffices to look at the case when $p>q,$ which we will assume from now on.
	
	We let $\Sigma$ be the image of $\Psi^{pq}.$
	Consider $\varphi(r,\theta):=\cos(2\theta),$ which is well-defined on $\Psi^{pq}$ for all $p$ and $q$ based on \eqref{eq:psi-quotient}.
	Then
	\begin{align*}
		|\n\varphi|^2
		= g^{\theta\theta}\varphi_\theta^2
		= \frac 1{2(p+q)\omega} \cdot 4\sin^2(2\theta)
	\end{align*}
	where $\omega(r)=p\cos^2 r+q\sin^2 r.$
	By direct calculations, 
	\begin{align*}
		|\h|^2
		= \frac{|\N_1|^2}{4\omega^2}
		= \frac{p+q}{2\omega},\,\,\,
		|\td \Psi^{pq}|^2= \frac{2(p+q)}p \cos^2r + \frac{2(p+q)}q \sin^2r,
	\end{align*}
	and the volume form of $\td \Psi^{pq}$ is $\dfrac{2(p+q)\omega}{\sqrt{pq}} d\theta\,dr.$
	Combining these, we derive from Lemma~\ref{lem:integral-of-phiH} that
	\begin{align*}
		4\pi\, Q_F(\varphi\h)
		&= \int_\Sigma \pr{|\n\varphi|^2 - \varphi^2}|\h|^2 e^{-|x|^2/4}\,dx\\
		&= \int_0^{2\pi} \int_0^{2\pi} 
		\pr{\frac 1{2(p+q)\omega} \cdot 4\sin^2(2\theta) - \cos^2(2\theta)} \cdot \frac{p+q}{2\omega} 
		\cdot e^{-|\td \Psi^{pq}|^2/4}\cdot\frac{2(p+q)\omega}{\sqrt{pq}}\, d\theta \,dr\\
		&= \pi \int_0^{2\pi} 
		\pr{\frac 2{(p+q)\omega}-1}\cdot \frac{p+q}{2\omega} 
		\cdot e^{-|\td \Psi^{pq}|^2/4}\cdot\frac{2(p+q)\omega}{\sqrt{pq}}\, dr.
	\end{align*}
	Note that $\omega(r)
	= p\cos^2r + q\sin^2r
	\ge q.$
	Since $p>q\ge 1,$ this implies $p+q>2$ and hence $Q_F(\varphi\h)<0.$

	Next, we verify the orthogonality conditions.
	First, 
	\begin{align*}
		\int_\Sigma \pair{\varphi\h,\h} e^{-|x|^2/4}\,dx
		&= \int_0^{2\pi}  \int_0^{2\pi} 
		\cos(2\theta) \cdot \frac{p+q}{2\omega} 
		\cdot e^{-|\td \Psi^{pq}|^2/4}\cdot\frac{2(p+q)\omega}{\sqrt{pq}}\, d\theta \,dr
		= 0.
	\end{align*}
	Second,
	\begin{align}\label{eq:orth-psi-21}
		\int_\Sigma \varphi\h\, e^{-|x|^2/4}\,dx
		&= \int_0^{2\pi}  \int_0^{2\pi} 
		\cos(2\theta) \cdot \frac 1{2\omega}\N_1
		\cdot e^{-|\td \Psi^{pq}|^2/4}\cdot\frac{2(p+q)\omega}{\sqrt{pq}}\, d\theta \,dr.
	\end{align}
	For the two complex coordinates, the $\theta$-parts of the integrals are
	\begin{align*}
		\int_0^{2\pi}
		\cos(2\theta) \cdot e^{ip\theta}\,d\theta
		\,\,\,\text{ and }\,\,\,
		\int_0^{2\pi}
		\cos(2\theta) \cdot e^{iq\theta}\,d\theta.
	\end{align*}
	Therefore, the vector-valued orthogonality holds if $p\neq 2$ and $q\neq 2.$
	This shows that $\Psi^{pq}$ is $F$-unstable for $(p,q)\neq (2,1)$ or $(1,1).$ 
	
	It remains to check the case when $(p,q)=(2,1).$
	In this case, the second coordinate of \eqref{eq:orth-psi-21} vanishes since $q=1,$ and the first coordinate is
	\begin{align*}
	\int_0^{2\pi}  \int_0^{2\pi} 
	\cos(2\theta) \cdot \frac 1{2\omega}\pr{-2\sqrt 3 e^{2i\theta}\cos r}
	\cdot e^{-|\td \Psi^{21}|^2/4}\cdot\frac{6\omega}{\sqrt{2}}\, d\theta \,dr,
	\end{align*}
	whose $r$-part is
	\begin{align*}
	\int_0^{2\pi} 
	\cos r
	\cdot e^{-|\td \Psi^{21}|^2/4}\cdot\omega\,dr=0
	\end{align*}
	since $\cos(r+\pi)=-\cos r$ and the other factors are both positive and $\pi$-periodic.
	This proves the $F$-instability of $\Psi^{21}$ and finishes the proof. 
\end{proof}

\begin{remark}
	As pointed out in \cite{LZ17}, the Clifford torus $\Psi^{11}$ is Lagrangian $F$-unstable but Hamiltonian $F$-stable.
	All the other $\Psi^{pq}$'s are Hamiltonian $F$-unstable from the proof.
\end{remark}

\subsection{The (2,1)-cylinder case}
\label{sec:pq-eq-21}

We prove the following result which verifies the proposal in \cite{BLZ}*{Remark~7.3}.
We remark that the theorem also follows from Theorem~\ref{thm:F-stable-classification} directly.

\begin{thm}
    The immersed shrinker $\td F^{21}$ is $F$-unstable.
\end{thm}

\begin{proof}
    Following \cite{BLZ}*{Remark~7.3}, consider
    $$V=\frac{\sinh(2r)}{2\omega}\N_1
    =\sinh(2r)\cdot\h.$$
    We compute
    \begin{align*}
    |\n \sinh(2r)|^2
    = g^{rr}\pr{\bd_r\sinh(2r)}^2
    = \frac 1\omega \cdot 4\cosh^2(2r),
    \end{align*}
    and hence Lemma~\ref{lem:integral-of-phiH} implies
    \begin{align*}
    4\pi\,Q_F(V)
    &= \int_\Sigma \pr{|\n\sinh(2r)|^2 - \sinh^2(2r)}|\h|^2 e^{-|x|^2/4}\,dx\\
    &= \int_{-\infty}^\infty \int_0^{2\pi} 
    \pr{\frac 1\omega \cdot 4\cosh^2(2r) - \sinh^2(2r)} 
    \cdot \frac{1}{2\omega} 
    \cdot e^{-|F^{21}|^2/4}\cdot\sqrt 2\omega\, d\theta \,dr\\
    &= \sqrt 2\pi \int_{-\infty}^\infty 
    \pr{\frac 1\omega \cdot 4\cosh^2(2r) - \sinh^2(2r)} 
    e^{-(\cosh^2r+2\sinh^2r))/4}\,dr.
    \end{align*}
    This is an explicit integral in $r$ and is approximately $-4.32.$
    Thus, $Q_F(V)<0.$
    
    To see the orthogonality conditions, in the notations of \cite{BLZ}, a normal vector is written by
    \begin{align*}
    U = \frac{u}{g_{\theta\theta}}\N_1 + \frac{v}{g_{rr}}\N_2
    \end{align*}
    where $u$ and $v$ are decomposed into Fourier modes.
    Thus, the $V$ above corresponds to $u=\sinh(2r),$ which is in the mode $m=0.$
    It is orthogonal to the dilation, which is given by
    $u=$ constant.
    Thus, $V$ is Gaussian-orthogonal to $\h.$
    The rest of the negative directions are in modes $m\ge 1,$ so they are automatically orthogonal. Note that both $|V|$ and $|\td F^{21}|$ are of order $e^r$, so we still have $V \in S_\Sigma$. 
    The instability now follows from Proposition~\ref{prop:LL15}.
\end{proof}

\appendix

\section{Negativity of trigonometric integrals}
\label{sec:app}

In this appendix, we prove that the integrals given by \eqref{eq:neg-in-app}, \eqref{eq:neg-in-app-2}, \eqref{eq:neg-in-app-3}, and \eqref{eq:neg-in-app-4} are all negative. 

First, \eqref{eq:neg-in-app} says that for $p\ge 4,$
\begin{align*}
\int_0^\infty \pr{\frac 6\omega - \frac{4p(p-1)}{\omega^2}}dr <0
\end{align*}
where $\omega = p\cosh^2r + (p-1)\sinh^2r.$
By a change of variables $t=\tanh r,$ we get
\begin{align*}
\int_0^\infty \pr{\frac 6\omega - \frac{4p(p-1)}{\omega^2}} dr
&= \int_0^1 \pr{\frac 6{p+(p-1)t^2} - \frac{4p(p-1)(1-t^2)}{\pr{p+(p-1)t^2}^2} } dt\\
&= (4p+6) \int_0^1 \frac{dt}{p+(p-1)t^2}
+ (-8p^2+4p) \int_0^1 \frac{dt}{\pr{p+(p-1)t^2}^2}.
\end{align*}
By the standard formulas of integrating $1/(a+bt^2)$ and $1/(a+bt^2)^2,$ we get
\begin{align*}
\int_0^\infty \pr{\frac 6\omega - \frac{4p(p-1)}{\omega^2}} dr
=&\, (4p+6) \cdot \frac 1{\sqrt{p(p-1)}}\arctan\sqrt{\frac{p-1}p}\\
&+ (-8p^2+4p)\pr{\frac 1{2p(2p-1)} + \frac 1{2p\sqrt{p(p-1)}}\arctan\sqrt{\frac{p-1}p}}\\
=&\, \frac 8{\sqrt{p(p-1)}} \arctan\sqrt{\frac{p-1}p}
-2.
\end{align*}
Note that $\arctan x<x $ for $x>0$. 
We then have 
$$ \frac 8{\sqrt{p(p-1)}} \arctan\sqrt{\frac{p-1}p}
-2< \frac 8{p}-2\leq 0 $$
for all $p\ge 4$ and hence \eqref{eq:neg-in-app} follows.

Next, \eqref{eq:neg-in-app-2} says that for $p>q,$
\begin{align*}
\int_0^{2\pi}
\pr{
\frac{2}{(p+q)}\cdot \frac{\sin^22r}{p\cos^2r+q\sin^2r}
- \frac{\cos^22r}{(p\cos^2r+q\sin^2r)^2}
}dr<0.
\end{align*}
Note that 
\begin{equation}\label{eq:sin-ibp}
\begin{split}
\pr{\frac{\sin 2r}{p\cos^2r+q\sin^2r}}'
&= \frac{2\cos 2r(p\cos^2r+q\sin^2r)-\sin 2r(-2p\cos r\sin r +2q\sin r\cos r)}{(p\cos^2r+q\sin^2r)^2}\\
&= \frac{2\cos 2r\pr{p\frac{1+\cos 2r}2 + q\frac{1-\cos 2r}2} + (p-q)\pr{1-\cos^22r}}{(p\cos^2r+q\sin^2r)^2}\\
&= \frac{(p+q)\cos 2r+(p-q)}{(p\cos^2r+q\sin^2r)^2}.
\end{split}
\end{equation}
Integration by parts and rearranging using this formula then implies
\begin{align*}
& \int_0^{2\pi}
\pr{
\frac{2}{(p+q)}\cdot \frac{\sin^22r}{p\cos^2r+q\sin^2r}
- \frac{\cos^22r}{(p\cos^2r+q\sin^2r)^2}
}dr\\
=& \int_0^{2\pi} \pr{
\frac{\cos 2r}{(p+q)}\cdot \frac{(p+q)\cos 2r+(p-q)}{(p\cos^2r+q\sin^2r)^2}
- \frac{\cos^22r}{(p\cos^2r+q\sin^2r)^2}
}dr\\
=& \int_0^{2\pi} \frac{p-q}{p+q}\cdot \frac{\cos 2r}{(p\cos^2r+q\sin^2r)^2} \, dr\\
=& \int_0^{2\pi} -\frac{(p-q)^2}{(p+q)^2}\cdot \frac{1}{(p\cos^2r+q\sin^2r)^2}\,dr,
\end{align*}
which is negative when $p>q.$
Hence, \eqref{eq:neg-in-app-2} follows.

Finally, we use \eqref{eq:sin-ibp} in \eqref{eq:neg-in-app-3} and \eqref{eq:neg-in-app-4} as well.
Note that \eqref{eq:sin-ibp} implies
\begin{align*}
\pr{\frac{\sin 2r}{p\cos^2r+q\sin^2r}}'
= \frac{(p+q)\cos 2r+(p-q)}{(p\cos^2r+q\sin^2r)^2}
&= \frac{(p+q)(\cos^2r-\sin^2r)+(p-q)(\cos^2r+\sin^2r)}{(p\cos^2r+q\sin^2r)^2}\\
&= \frac{2p\cos^2r - 2q\sin^2r}{(p\cos^2r+q\sin^2r)^2},
\end{align*}
which implies
\begin{align*}
\int_0^{2\pi}
\frac{p\cos^2r}{(p\cos^2r+q\sin^2r)^2}\,dr
= \int_0^{2\pi}
\frac{q\sin^2r}{(p\cos^2r+q\sin^2r)^2}\,dr.
\end{align*}
Taking the sum of the left and right hand sides further implies
\begin{align}\label{eq:cos-to-sin}
\int_0^{2\pi}
\frac{p\cos^2r}{(p\cos^2r+q\sin^2r)^2}\,dr
= \int_0^{2\pi}
\frac{q\sin^2r}{(p\cos^2r+q\sin^2r)^2}\,dr
= \frac 12 \int_0^{2\pi}
\frac{1}{p\cos^2r+q\sin^2r}\,dr.
\end{align}
For \eqref{eq:neg-in-app-3}, we need 
\begin{align*}
\int_0^{2\pi}
    \pr{
    \frac{1}{2(p+q)}
    \cdot \frac{\cos^2r}{p\cos^2r+q\sin^2r}
    - \frac{\sin^2r}{(p\cos^2r+q\sin^2r)^2}
    }dr
    <0
\end{align*}
for $p$ even and $q$ odd.
By \eqref{eq:cos-to-sin}, we have
\begin{align*}
&\int_0^{2\pi}
    \pr{
    \frac{1}{2(p+q)}
    \cdot \frac{\cos^2r}{p\cos^2r+q\sin^2r}
    - \frac{\sin^2r}{(p\cos^2r+q\sin^2r)^2}
    }dr\\
=& \int_0^{2\pi}
    \pr{
    \frac{1}{2(p+q)}
    \cdot \frac{\cos^2r}{p\cos^2r+q\sin^2r}
    - \frac 1{2q} \frac{1}{p\cos^2r+q\sin^2r}
    }dr\\
\le& \int_0^{2\pi}
    \pr{
    \frac{1}{2(p+q)}
    \cdot \frac{1}{p\cos^2r+q\sin^2r}
    - \frac 1{2q} \frac{1}{p\cos^2r+q\sin^2r}
    }dr
    <0.
\end{align*}
Similarly, for \eqref{eq:neg-in-app-4}, we need 
\begin{align*}
\int_0^{2\pi}
    \pr{
    \frac{1}{2(p+q)}
    \cdot \frac{\sin^2r}{p\cos^2r+q\sin^2r}
    - \frac{\cos^2r}{(p\cos^2r+q\sin^2r)^2}
    }dr
    <0
\end{align*}
for $p$ odd and $q$ even.
By \eqref{eq:cos-to-sin}, we have
\begin{align*}
&\int_0^{2\pi}
    \pr{
    \frac{1}{2(p+q)}
    \cdot \frac{\sin^2r}{p\cos^2r+q\sin^2r}
    - \frac{\cos^2r}{(p\cos^2r+q\sin^2r)^2}
    }dr\\
=& \int_0^{2\pi}
    \pr{
    \frac{1}{2(p+q)}
    \cdot \frac{\sin^2r}{p\cos^2r+q\sin^2r}
    - \frac 1{2p} \frac{1}{p\cos^2r+q\sin^2r}
    }dr\\
\le& \int_0^{2\pi}
    \pr{
    \frac{1}{2(p+q)}
    \cdot \frac{1}{p\cos^2r+q\sin^2r}
    - \frac 1{2p} \frac{1}{p\cos^2r+q\sin^2r}
    }dr
    <0.
\end{align*}
Hence, \eqref{eq:neg-in-app-3} and \eqref{eq:neg-in-app-4} follow.

\end{document}